\documentclass[11pt]{amsart}

\usepackage[T1]{fontenc}
\usepackage{lmodern}
\usepackage[utf8]{inputenc}
\usepackage[british]{babel}
\usepackage{amssymb}
\usepackage[margin=1in]{geometry}
\usepackage[hidelinks]{hyperref}
\usepackage{tikz-cd}

\DeclareMathOperator{\Age}{Age}
\DeclareMathOperator{\Th}{Th}
\DeclareMathOperator{\dom}{dom}
\DeclareMathOperator{\depth}{depth}
\DeclareMathOperator{\arity}{arity}

\newcommand{\Los}{\L{}o\'s}

\theoremstyle{plain}
\newtheorem{theorem}{Theorem}[section]
\newtheorem{proposition}[theorem]{Proposition}
\newtheorem{lemma}[theorem]{Lemma}
\newtheorem{corollary}[theorem]{Corollary}

\theoremstyle{definition}
\newtheorem{definition}[theorem]{Definition}
\newtheorem{example}[theorem]{Example}
\newtheorem{question}[theorem]{Question}

\theoremstyle{remark}
\newtheorem{remark}[theorem]{Remark}

\numberwithin{equation}{section}

\title{On Fra\"iss\'e Limits and Models of Pseudofinite Theories Arising as Cohesive Products of Finite Structures}
\author{Luke Mooney-Foley}
\date{\today}

\begin{document}

\begin{abstract}
We consider realisations of Fra\"iss\'e limits and models of pseudofinite theories as cohesive products of finite structures. A countably infinite locally finite Fra\"iss\'e limit $\mathcal{F}$ in a finite language admits a uniformly computable sequence of members of its age whose every cohesive product is isomorphic to $\mathcal{F}$ if and only if the age is computably representable and uniformly locally finite. Thus $(\mathbb{Q};<)$ and the countable atomless Boolean algebra each admit such a sequence, while neither is elementarily equivalent to any ultraproduct of finite structures. For each finite language, we construct a single uniformly computable sequence of finite structures whose cohesive products realise every countably infinite uniformly locally finite Fra\"iss\'e limit in that language. If the complete theory of such a Fra\"iss\'e limit is $\Delta_2$, there is a uniformly computable sequence of finite structures whose every cohesive product is isomorphic to that Fra\"iss\'e limit. In a finite relational language, we provide a countably infinite Fra\"iss\'e limit arising as a cohesive product of a uniformly computable sequence of finite structures, yet not of any such sequence from its age. A complete consistent theory $T$ in a finite language admits a uniformly decidable sequence of finite structures at least one of whose cohesive products is a model of $T$ if and only if $T$ is pseudofinite, whereas $T$ admits such a sequence whose every cohesive product is a model of $T$ if and only if $T$ is pseudofinite and $\Delta_2$. For a prescribed isomorphism-closed class of finite factors, pseudofiniteness is replaced in both cases by the existence of one uniformly decidable sequence of members of the class such that every finite subset of $T$ is satisfied by some member of that sequence.
\end{abstract}

\maketitle

\section{Introduction}
\label{sec:introduction}

The study of cohesive products has its origin in Skolem's construction of a countable nonstandard model of arithmetic, which is obtained by identifying arithmetical functions that coincide almost everywhere on an infinite set cohesive for the arithmetical sets. Restricting the arithmetical definability of the functions restricts the preservation of first-order truth; Feferman, Scott, and Tennenbaum established that the corresponding construction with total computable functions and a set cohesive for the computable sets does not yield a model of Peano arithmetic; see Lerman~\cite{lerman70}. Such constructions are further studied in~\cite{hirschfeld75models,hirschfeld75forcing,mclaughlin89,mclaughlin90,mclaughlin92,mclaughlin93,mclaughlin07,nelson92,shavrukov16,shavrukov20}, among other works.

Dimitrov~\cite{dimitrov09} introduced cohesive powers for arbitrary computable structures. Given a uniformly computable sequence $(\mathcal{A}_n)_{n\in\omega}$ of structures in a computable language and a set $C$ cohesive for the c.e.\ sets, the cohesive product $\prod_C\mathcal{A}_n$ is formed from partial computable functions $\Phi$ defined almost everywhere on $C$ satisfying $\Phi(n)\in A_n$ whenever $\Phi(n){\downarrow}$, identifying functions coinciding almost everywhere on $C$. The cohesive set $C$ determines an ultrafilter on the Boolean algebra generated by the c.e.\ sets, while the restriction to partial computable representative functions ensures that the cohesive product is at most countable. When the factors $\mathcal{A}_n$ are all a fixed structure $\mathcal{A}$, this construction yields the cohesive power of $\mathcal{A}$. Effective transfer and saturation results were established in~\cite{dimitrov23}; the latter were subsequently strengthened by Shafer~\cite{shafer26}.

Motivated by characterising computable structures isomorphic to their cohesive powers, the authors of~\cite{dimitrov23} established that every infinite uniformly locally finite ultrahomogeneous computable structure in a finite language is isomorphic to each of its cohesive powers. Thus any computable presentation of familiar Fra\"iss\'e limits, including the rational linear order, the countable random graph, and the countable atomless Boolean algebra, is preserved up to isomorphism under cohesive powers. In this article, rather than further characterising cohesive powers of computable Fra\"iss\'e limits, we investigate the realisability of a Fra\"iss\'e limit as a cohesive product of a uniformly computable sequence of finite structures, considering factors drawn from its age and from the class of all finite structures.

This investigation lies within effective Fra\"iss\'e theory and effective asymptotic model theory. Fra\"iss\'e theory constructs a countable ultrahomogeneous structure by satisfying extension requirements for its finitely generated substructures, while elementary approximation by finite structures imposes finite satisfiability conditions on its theory. For an isomorphism-closed class $\mathbf{K}$ of finite structures, a structure $\mathcal{A}$ is $\mathbf{K}$-pseudofinite if every finite subset of $\Th(\mathcal{A})$ has a model in $\mathbf{K}$. This relative notion, studied by Kruckman in his work on pseudofinite Fra\"iss\'e limits~\cite{kruckman16,kruckman19}, distinguishes approximation by arbitrary finite structures from approximation within a prescribed class of finite structures.

As cohesive products do not necessarily admit full transfer, finiteness of the factors does not impose pseudofiniteness on the cohesive product without assuming that the factors are uniformly decidable. We therefore distinguish uniform computability of the atomic diagrams from uniform computability of the elementary diagrams, allowing finite domains to be uniformly computable without requiring their canonical finite-set codes, or equivalently their cardinalities, to be uniformly computable. Thus every individual factor is decidable, while the sequence need not be uniformly decidable.

For the effectiveness of the age, we adopt computable representability in the sense of Csima, Harizanov, Miller, and Montalb\'an~\cite{csima11}. For a locally finite age in a finite language, this is equivalent by Proposition~\ref{prop:representation-equivalence} to the existence of a uniformly decidable sequence of representatives covering every isomorphism type in the class. A class is uniformly locally finite if, for each tuple length, there is a finite bound on the cardinalities of the substructures generated by tuples of that length throughout the class.

We establish in Theorem~\ref{thm:age-realisation-criterion} that if $\mathbf{K}$ is a Fra\"iss\'e class of finite structures in a finite language, with countably infinite Fra\"iss\'e limit $\mathcal{F}$, then there is a uniformly computable sequence of members of $\mathbf{K}$ whose every cohesive product is isomorphic to $\mathcal{F}$ if and only if $\mathbf{K}$ is computably representable and uniformly locally finite. In a finite relational language, uniform local finiteness is immediate, so computable representability alone characterises the existence of such a sequence by Corollary~\ref{cor:relational-age}.

For example, by Propositions~\ref{prop:rational-order} and~\ref{prop:atomless-boolean}, both $(\mathbb{Q};<)$ and the countable atomless Boolean algebra arise as cohesive products of uniformly computable sequences from their respective ages over every cohesive set. However, as neither structure is pseudofinite, and thus neither has a model of its theory realisable as any ultraproduct of finite structures, neither can arise as a cohesive product of a uniformly decidable sequence of finite structures, even when the factors are not required to belong to its age.

Drawing factors from arbitrary finite structures, we establish in Theorem~\ref{thm:universal-sequence} that, for each finite language, there is a single uniformly computable sequence of finite structures whose cohesive products realise every countably infinite uniformly locally finite Fra\"iss\'e limit in that language. Theorem~\ref{thm:arbitrary-age-separation} exhibits a Fra\"iss\'e limit in a finite relational language that admits such a realisation but does not arise as a cohesive product of any uniformly computable sequence of members of its age. Further, Theorem~\ref{thm:delta2-theory-computable} establishes that if a countably infinite uniformly locally finite Fra\"iss\'e limit $\mathcal{F}$ in a finite language has a $\Delta_2$ complete theory, then there exists a uniformly computable sequence of finite structures whose every cohesive product is isomorphic to $\mathcal{F}$.

For uniformly decidable sequences, however, full effective transfer imposes finite satisfiability conditions. We show in Corollary~\ref{cor:pseudofinite-realisation} that a complete consistent theory $T$ in a finite language has a model realised as a cohesive product of a uniformly decidable sequence of finite structures if and only if $T$ is pseudofinite, and that a single uniformly decidable sequence can be chosen whose every cohesive product models $T$ if and only if $T$ is pseudofinite and $\Delta_2$. The relative characterisation in Theorem~\ref{thm:relative-pseudofinite} allows a prescribed class $\mathbf{K}$ of finite factors, retaining the requirement that finite satisfiability be witnessed within one uniformly decidable sequence. When $\mathbf{K}$ is computably representable, this requirement is precisely $\mathbf{K}$-pseudofiniteness by Remark~\ref{rem:relative-pseudofinite}.

For a computably representable Fra\"iss\'e class of finite structures in a finite language, Theorem~\ref{thm:decidable-fraisse-age} establishes that realisation of its countably infinite Fra\"iss\'e limit by uniformly decidable factors from the age is equivalent to uniform local finiteness together with finite satisfiability of the theory of the Fra\"iss\'e limit in the age. Considering arbitrary finite factors replaces this latter condition by pseudofiniteness, by Corollary~\ref{cor:decidable-fraisse-arbitrary}. In either case, realisation over one cohesive set can be replaced by a suitable single sequence realising the Fra\"iss\'e limit over every cohesive set. Countable categoricity then turns the model-existence conclusions into isomorphism conclusions.

These distinctions have a classical counterpart for countably categorical structures in general; for a countably categorical structure $\mathcal{A}$ in a finite language, the finite model property requires every finite subset of $\Th(\mathcal{A})$ to have a finite model, whereas the finite submodel property requires such a fragment to hold in a finite substructure of $\mathcal{A}$. Macpherson~\cite[Question~3.2.2]{macpherson11} asks whether the finite model property implies the finite submodel property. When the age is computably representable, Corollary~\ref{cor:pseudofinite-realisation}, Theorem~\ref{thm:relative-pseudofinite}, and Remark~\ref{rem:relative-pseudofinite} identify these properties with realisations as cohesive products of uniformly decidable sequences drawn, respectively, from all finite structures and from the age. For general ages, Theorem~\ref{thm:relative-pseudofinite} demonstrates that the latter realisation also requires an effective supply of finite witnesses. This leads to Question~\ref{quest:effective-macpherson}, asking whether a countably categorical structure can admit a realisation as a cohesive product of a uniformly decidable sequence of finite structures but no such realisation using a sequence from its age.

\section{Cohesive products and Fra\"iss\'e limits}
\label{sec:foundations}

We refer the reader to Hodges~\cite{hodges93} for background in model theory, to Soare~\cite{soare87} for computability theory, and to Ash and Knight~\cite{ash00} and Montalb\'an~\cite{montalban21} for computable structure theory.

In this section, we define cohesive products, recording their effective transfer and saturation theorems, and recall the classical characterisation of Fra\"iss\'e limits by ages and extension properties. For sequences of finite structures, we separate uniform computability from uniform decidability.

\subsection{Definitions, conventions, and notation}
\label{subsec:conventions}

We denote first-order languages by Fraktur letters, structures by calligraphic letters, and their domains by the corresponding italic Roman letters. All structures have nonempty domains, and all relation and function symbols have positive arity. A language is \emph{relational} if it has no function or constant symbols. We consider only countable languages and countable structures unless stated otherwise. We denote the first-order theory of an $\mathfrak{L}$-structure $\mathcal{A}$ by $\Th(\mathcal{A})$. All theories are deductively closed.

A tuple is denoted by $\vec{a}$, and its length by $|\vec{a}|$. Given tuples $\vec{a}$ and $\vec{b}$, we write $\vec{a}\vec{b}$ for their concatenation. The cardinality of a set $X$ is denoted by $|X|$, and for a subset $X\subseteq\omega$, we write $\overline{X}=\omega\setminus X$ for its complement. We identify a set with its characteristic function, so that $X(n)$ is $1$ or $0$ according to whether $n\in X$ or $n\notin X$. We fix a canonical indexing of the finite sets $(D_u)_{u\in\omega}$, defined so that $D_0=\emptyset$ and $u=\sum_{x\in D_u}2^x$ for $u>0$, and a bijective computable pairing function $\langle\cdot,\cdot\rangle:\omega^2\to\omega$.

Let $(\Phi_e)_{e\in\omega}$ be an acceptable enumeration of the partial computable functions. We write $\Phi(n){\downarrow}$ if the computation converges, write $\Phi(n){\uparrow}$ otherwise, and denote the domain of a partial function $\Phi$ by $\dom(\Phi)$. Similarly, we write $\Phi_{e,s}(n){\downarrow}$ when the computation converges within $s$ steps, and we write $\Phi_{e,s}(n){\uparrow}$ otherwise.

For $X,Y\subseteq\omega$, we write $X\leq_T Y$ to denote that $X$ is Turing reducible to $Y$. The Turing jump of a set $X$ is denoted by $X^\prime$; in particular, $\emptyset^\prime$ denotes the halting set.

We write $\Sigma_n$ and $\Pi_n$ for the usual first-order prenex classes, with $\Sigma_0=\Pi_0$ consisting of the quantifier-free formulae. We use $\Sigma_n$, $\Pi_n$, and $\Delta_n$ to denote the classes of the arithmetical hierarchy. The context distinguishes these uses.

Let $\mathcal{A}$ be a structure in a computable language with domain $A\subseteq\omega$. We say that $\mathcal{A}$ is \emph{computable} if $A$ is computable and the atomic diagram of $\mathcal{A}$, or equivalently its quantifier-free diagram, is computable. We say that $\mathcal{A}$ is \emph{$n$-decidable} or \emph{decidable} if $A$ is computable together with the $\Sigma_n$-elementary or elementary diagram of $\mathcal{A}$, respectively.

A sequence $(\mathcal{A}_i)_{i\in\omega}$ of structures in a computable language with domains $A_i\subseteq\omega$ is said to be \emph{uniformly computable}, \emph{uniformly $n$-decidable}, or \emph{uniformly decidable} if the domains $A_i$ are uniformly computable and the corresponding sequence of quantifier-free, $\Sigma_n$-elementary, or elementary diagrams is uniformly computable.

For $X,Y\subseteq\omega$, we write $X\subseteq^* Y$ to denote that $X\setminus Y$ is finite.

For an infinite set $X$, we say that an assertion holds \emph{almost everywhere on $X$} if it fails at only finitely many elements of $X$.

\begin{definition}
An infinite set $C\subseteq\omega$ is \emph{cohesive} if, for every c.e.\ set $W$, either $C\subseteq^* W$ or $C\subseteq^*\overline{W}$.
\end{definition}

More generally, if $C$ is cohesive and $X$ is a Boolean combination of c.e.\ sets, then either $C\subseteq^* X$ or $C\subseteq^*\overline{X}$.

Friedberg's construction of a maximal set~\cite[Theorem~2]{friedberg58} yields the existence of co-c.e.\ cohesive sets.

\begin{theorem}[Friedberg]
\label{thm:coce-cohesive}
There exists a co-c.e.\ cohesive set.
\end{theorem}

\begin{remark}
\label{rem:carrier-cohesive}
Theorem~\ref{thm:coce-cohesive} implies that every infinite computable set contains a co-c.e.\ cohesive subset. Indeed, let $X\subseteq\omega$ be an infinite computable set, and let $f:\omega\to X$ be its strictly increasing computable enumeration. If $C$ is a co-c.e.\ cohesive set, then $f(C)$ is an infinite subset of $X$, and for every c.e.\ set $W$, the preimage $f^{-1}(W)$ is c.e., and it follows that either $f(C)\subseteq^* W$ or $f(C)\subseteq^*\overline{W}$. Finally, as $\overline{f(C)}=\overline{X}\cup f(\overline{C})$, the set $f(C)$ is co-c.e., as required.
\end{remark}

We also record the following form of the limit lemma; see~\cite[Lemma~III.3.3]{soare87}.

\begin{lemma}[Limit lemma]
\label{lem:limit-lemma}
A set $X\subseteq\omega$ is $\Delta_2$ if and only if there is a total computable function $f:\omega^2\to\{0,1\}$ such that, for every $n\in\omega$, $\lim_{s\to\infty}f(n,s)=X(n)$.
\end{lemma}

\subsection{The cohesive product, effective transfer, and effective saturation}
\label{subsec:products-transfer}

We now define the cohesive product and make precise the comparison with classical ultraproducts. In place of an arbitrary index set, language, and collection of structures, we consider $\omega$, a computable language $\mathfrak{L}$, and a uniformly computable sequence $(\mathcal{A}_n)_{n\in\omega}$ of $\mathfrak{L}$-structures, respectively.

Fix a cohesive set $C$, and let $\mathcal{B}$ be the Boolean algebra of finite Boolean combinations of c.e.\ subsets of $\omega$. Cohesiveness ensures that $C$ is almost contained in either $X$ or $\overline{X}$ for every $X\in\mathcal{B}$, and it follows that $\mathcal{U}_C=\{X\in\mathcal{B}:C\subseteq^* X\}$ is an ultrafilter on $\mathcal{B}$, taking the role of an ultrafilter on the full power set $\mathcal{P}(\omega)$.

In place of arbitrary total choice functions, we consider partial computable functions $\Phi$ satisfying $\Phi(n)\in A_n$ whenever $\Phi(n){\downarrow}$, and $C\subseteq^*\dom(\Phi)$. For such functions, we define the equivalence relation $\equiv_C$ by setting $\Phi\equiv_C\Psi$ if $C\subseteq^*\{n:\Phi(n)=\Psi(n)\}$, where the equality $\Phi(n)=\Psi(n)$ is understood to require that $\Phi(n){\downarrow}$ and $\Psi(n){\downarrow}$.

The domain of the cohesive product $\mathcal{M}=\prod_C\mathcal{A}_n$ consists of the equivalence classes $[\Phi]$ under this relation, and we refer to each such function $\Phi$ as a \emph{representative} of the element $[\Phi]\in M$.

\begin{definition}
The \emph{cohesive product} $\mathcal{M}=\prod_C\mathcal{A}_n$ has as its domain the equivalence classes $[\Phi]$ under $\equiv_C$. For an $m$-tuple of representatives $\vec{\Phi}=(\Phi_0,\ldots,\Phi_{m-1})$, we write $[\vec{\Phi}]=([\Phi_0],\ldots,[\Phi_{m-1}])$, write $\vec{\Phi}(n){\downarrow}$ if $\Phi_j(n){\downarrow}$ for all $j<m$, and denote the resulting tuple by $\vec{\Phi}(n)=(\Phi_0(n),\ldots,\Phi_{m-1}(n))$; when $m=0$, the empty tuple is regarded as convergent at every $n$. For an $\mathfrak{L}$-structure $\mathcal{A}$ and a formula $\phi(\vec{x})$, the assertion $\mathcal{A}\models\phi(\vec{\Phi}(n))$ is understood to require that $\vec{\Phi}(n){\downarrow}$.

For an $m$-ary relation symbol $R$, define
$$
\mathcal{M}\models R([\vec{\Phi}])\quad\Longleftrightarrow\quad C\subseteq^*\{n:\mathcal{A}_n\models R(\vec{\Phi}(n))\}.
$$
The latter set is c.e., so the relation holds exactly when this set belongs to $\mathcal{U}_C$, as in the classical ultraproduct construction.

For an $m$-ary function symbol $f$, define
$$
f^{\mathcal{M}}([\vec{\Phi}])=[\Psi],
$$
where $\Psi(n)=f^{\mathcal{A}_n}(\vec{\Phi}(n))$ whenever $\vec{\Phi}(n){\downarrow}$, leaving $\Psi(n)$ undefined otherwise. Since each $\mathcal{A}_n$ is closed under $f$ and $C\subseteq^*\dom(\Phi_j)$ for all $j<m$, it follows that $C\subseteq^*\dom(\Psi)$, and $\Psi$ is a representative of $f^{\mathcal{M}}([\vec{\Phi}])$.

For a constant symbol $c$, define
$$
c^{\mathcal{M}}=[\,n\mapsto c^{\mathcal{A}_n}\,].
$$
\end{definition}

When every factor of a cohesive product is a fixed computable structure $\mathcal{A}$, we write $\prod_C\mathcal{A}$ and say that this is the \emph{cohesive power} of $\mathcal{A}$ over $C$.

Every cohesive product is nonempty and at most countable. Indeed, we may computably select the least element of each factor, yielding a representative, and countability follows as there are only countably many partial computable functions. In a cohesive power, constant representatives give a canonical embedding of the factor structure. If the factor structure is finite, then every representative is constant almost everywhere on $C$, so this embedding is an isomorphism. An infinite computable structure has countably infinite cohesive powers, since the canonical embedding supplies infinitely many elements; see also the discussion following~\cite[Definition~2.2]{dimitrov23}.

\begin{remark}
\label{rem:representative-restriction}
Let $C$ be cohesive, and suppose that $\Phi$ is a partial computable function satisfying $\Phi(n){\downarrow}\in A_n$ for almost all $n\in C$. Define the partial computable function $\widehat{\Phi}$ by
$$
\widehat{\Phi}(n)=\begin{cases}
\Phi(n)&\text{if }\Phi(n){\downarrow}\in A_n,\\
{\uparrow}&\text{otherwise.}
\end{cases}
$$
Then $\widehat{\Phi}$ satisfies $\widehat{\Phi}(n)\in A_n$ whenever $\widehat{\Phi}(n){\downarrow}$, and $C\subseteq^*\dom(\widehat{\Phi})$, so $\widehat{\Phi}$ is a representative of an element $[\widehat{\Phi}]\in\prod_C\mathcal{A}_n$. Since $\Phi$ and $\widehat{\Phi}$ coincide almost everywhere on $C$, we identify $\Phi$ with $\widehat{\Phi}$ and write $[\Phi]$ for $[\widehat{\Phi}]$.
\end{remark}

We observe that passing to an infinite subset of the cohesive set does not change the product.

\begin{lemma}
\label{lem:thinning}
Let $\mathfrak{L}$ be computable, let $(\mathcal{A}_n)_{n\in\omega}$ be a uniformly computable sequence of $\mathfrak{L}$-structures, and let $C$ be cohesive. If $D\subseteq C$ is infinite, then $[\Phi]_C\mapsto[\Phi]_D$ is a canonical isomorphism $\prod_C\mathcal{A}_n\cong\prod_D\mathcal{A}_n$.
\end{lemma}

\begin{proof}
As any infinite subset of a cohesive set is itself cohesive, the set $D$ is cohesive. We claim that, for every c.e.\ set $W$, $C\subseteq^* W$ if and only if $D\subseteq^* W$. The forward implication is immediate. Conversely, if $D\subseteq^* W$, then $C\cap W$ is infinite, and cohesiveness of $C$ yields $C\subseteq^* W$.

Applying this equivalence first to $\dom(\Phi)$ shows that the functions that are representatives over $C$ and over $D$ coincide, and then applying it to the sets $\{n:\Phi(n)=\Psi(n)\}$ establishes that the equivalence relations also coincide. Hence the indicated map is a well-defined bijection.

Similarly, the relation truth sets in the definition of the product are c.e.; thus applying the same equivalence to these sets shows that the bijection preserves and reflects relations. Functions and constants are represented by the same partial computable functions. Hence the map is an isomorphism, as required.
\end{proof}

We shall often use the following effective version of \Los's theorem; see~\cite[Theorem~2.7 and Corollary~2.10]{dimitrov23}.

\begin{theorem}
\label{thm:transfer}
Let $\mathfrak{L}$ be computable, let $(\mathcal{A}_i)_{i\in\omega}$ be a uniformly $n$-decidable sequence of $\mathfrak{L}$-structures, and let $C$ be cohesive. Let $\vec{\Phi}=(\Phi_0,\ldots,\Phi_{m-1})$ be an $m$-tuple of representatives.

\begin{enumerate}
\item If $\phi$ is $\Sigma_{n+1}$ or $\Pi_{n+1}$, then
$$
\prod_C\mathcal{A}_i\models\phi([\vec{\Phi}])\quad\Longleftrightarrow\quad C\subseteq^*\{i:\mathcal{A}_i\models\phi(\vec{\Phi}(i))\}.
$$

\item If $\phi$ is $\Sigma_{n+2}$, then
$$
\prod_C\mathcal{A}_i\models\phi([\vec{\Phi}])\quad\Longrightarrow\quad C\subseteq^*\{i:\mathcal{A}_i\models\phi(\vec{\Phi}(i))\}.
$$

\item If $\phi$ is $\Pi_{n+2}$, then
$$
C\subseteq^*\{i:\mathcal{A}_i\models\phi(\vec{\Phi}(i))\}\quad\Longrightarrow\quad\prod_C\mathcal{A}_i\models\phi([\vec{\Phi}]).
$$
\end{enumerate}

If the factors are uniformly decidable, then the equivalence in the first assertion holds for every first-order formula.
\end{theorem}

\begin{definition}
Let $\mathfrak{L}$ be computable, let $\mathcal{A}$ be an $\mathfrak{L}$-structure, and let $\vec{c}=(c_0,\ldots,c_{\ell-1})$ be a finite tuple from $A$. Expand $\mathfrak{L}$ by adjoining constant symbols naming $\vec{c}$, and fix a finite nonempty tuple of distinct variables $\vec{x}=(x_0,\ldots,x_{m-1})$.

A \emph{type over $\vec{c}$ in $\mathcal{A}$} is a set $p(\vec{x};\vec{c})$ of formulae in this expanded language, with free variables among $\vec{x}$, which is finitely satisfiable in $\mathcal{A}$. Thus, for every finite $\Gamma\subseteq p$, there is $\vec{a}\in A^m$ satisfying every formula in $\Gamma$; the type need not be complete. A tuple $\vec{a}\in A^m$ \emph{realises} $p$ if $\mathcal{A}\models\phi(\vec{a};\vec{c})$ for every $\phi(\vec{x};\vec{c})\in p$.

The type is \emph{computable} if its set of formula codes is computable, and is a \emph{$\Sigma_n$-type} if all its formulae are $\Sigma_n$.

The structure $\mathcal{A}$ is \emph{recursively saturated} if it realises every computable type over every finite parameter set from $\mathcal{A}$, and is \emph{$\Sigma_n$-recursively saturated} if it realises every such computable $\Sigma_n$-type. A type is \emph{parameter-free} when no parameter names occur.
\end{definition}

We record the following established saturation results.

\begin{theorem}
\label{thm:effective-saturation}
Let $\mathfrak{L}$ be computable, let $(\mathcal{A}_i)_{i\in\omega}$ be a uniformly computable sequence of $\mathfrak{L}$-structures, and let $C$ be cohesive. Let $\mathcal{M}=\prod_C\mathcal{A}_i$. The following saturation conclusions hold over finite parameter sets from $\mathcal{M}$.

\begin{enumerate}
\item If $(\mathcal{A}_i)_{i\in\omega}$ is uniformly decidable, then $\mathcal{M}$ is recursively saturated.

\item If $(\mathcal{A}_i)_{i\in\omega}$ is uniformly $n$-decidable, where $n\geq 1$, then $\mathcal{M}$ is $\Sigma_n$-recursively saturated.

\item If $C$ is $\Delta_2$ and $(\mathcal{A}_i)_{i\in\omega}$ is uniformly $n$-decidable, where $n\geq 0$, then $\mathcal{M}$ is $\Sigma_{n+1}$-recursively saturated.
\end{enumerate}
\end{theorem}

The saturation assertions without a restriction on $C$ are~\cite[Theorem~2.16]{dimitrov23}, and the assertion for $\Delta_2$ cohesive sets is~\cite[Theorem~2.6]{shafer26}.

\begin{remark}
Observe that for the assertion on $\Delta_2$ cohesive sets, it suffices that $C$ contains an infinite $\Delta_2$ subset $D$. Indeed, $D$ is cohesive as an infinite subset of $C$, and Lemma~\ref{lem:thinning} yields $\prod_C\mathcal{A}_i\cong\prod_D\mathcal{A}_i$.
\end{remark}

\subsection{Sequences of finite structures}
\label{subsec:finite-sequences}

Although every finite structure in a finite language is decidable, this decidability is not necessarily uniform in a uniformly computable sequence. This distinction governs the scope of effective transfer, with Theorem~\ref{thm:transfer} providing transfer for every first-order formula across uniformly decidable sequences, while uniform computability alone yields only restricted transfer. This observation serves to separate the realisations of Fra\"iss\'e limits by uniformly computable finite factors in Sections~\ref{sec:computable-age} and~\ref{sec:computable-arbitrary} from the finite satisfiability requirements governing realisations of models of complete theories by uniformly decidable finite factors in Section~\ref{sec:decidable-realisations}.

The following proposition records conditions equivalent to uniform decidability. In particular, we record the equivalence of uniform decidability with uniform $1$-decidability.

\begin{proposition}
\label{prop:finite-uniform-decidability}
Let $\mathfrak{L}$ be finite, and let $(\mathcal{A}_n)_{n\in\omega}$ be a uniformly computable sequence of finite $\mathfrak{L}$-structures. The following are equivalent.

\begin{enumerate}
\item The sequence is uniformly decidable.

\item The sequence is uniformly $1$-decidable.

\item The function $n\mapsto |A_n|$ is computable.

\item There is a total computable function $f$ such that $A_n=D_{f(n)}$ for every $n$.
\end{enumerate}
\end{proposition}

\begin{proof}
Uniform decidability immediately implies uniform $1$-decidability.

Now suppose that the sequence is uniformly $1$-decidable. For $m\geq 2$, define
$$
\phi_m\equiv\exists x_0\cdots\exists x_{m-1}\bigwedge_{i<j<m}x_i\neq x_j.
$$
Since $\phi_m$ asserts that there are at least $m$ elements, the least $m\geq 2$ such that $\mathcal{A}_n\not\models\phi_m$ satisfies $m=|A_n|+1$. If $(\mathcal{A}_n)_{n\in\omega}$ is uniformly $1$-decidable, this search is effective, and since each $\mathcal{A}_n$ is finite, the search halts. It follows that $n\mapsto |A_n|$ is computable.

Next suppose that $n\mapsto |A_n|$ is computable. Given $n$, compute $|A_n|=m$, and then effectively recover the $m$ elements of $A_n$ in increasing numerical order by effectively determining membership of each candidate element, yielding a canonical finite-set index for $A_n$.

It remains to obtain uniform decidability from canonical finite-set indices. Indeed, compute $A_n=D_{f(n)}$ and decide satisfaction by induction on formulae, using the uniformly computable quantifier-free diagrams and the equivalences
$$
\mathcal{A}_n\models\exists x\,\phi(x,\vec{a})\quad\Longleftrightarrow\quad(\exists x\in D_{f(n)})\,\mathcal{A}_n\models\phi(x,\vec{a}),
$$
and
$$
\mathcal{A}_n\models\forall x\,\phi(x,\vec{a})\quad\Longleftrightarrow\quad(\forall x\in D_{f(n)})\,\mathcal{A}_n\models\phi(x,\vec{a}).
$$
It follows that $(\mathcal{A}_n)_{n\in\omega}$ is uniformly decidable.
\end{proof}

The following example demonstrates that uniform computability of a sequence of finite structures does not imply uniform $1$-decidability.

\begin{example}
\label{ex:halting-domains}
In the empty language, let $\mathcal{A}_e$ be the structure with domain
$$
A_e=\{0\}\cup\{s+1:\Phi_{e,s}(e){\downarrow}\ \&\ (\forall t<s)\,\Phi_{e,t}(e){\uparrow}\}.
$$

The domains $A_e$ are uniformly computable, since $0\in A_e$ for every $e$, while for $x>0$, membership $x\in A_e$ is decided by determining whether $\Phi_e(e)$ converges for the first time at stage $x-1$.

As there is at most one stage at which the computation first converges, each structure has cardinality at most two, with
$$
|A_e|=\begin{cases}
2&\text{if }\Phi_e(e){\downarrow},\\
1&\text{if }\Phi_e(e){\uparrow}.
\end{cases}
$$

Suppose that the sequence $(\mathcal{A}_e)_{e\in\omega}$ is uniformly $1$-decidable. Then the function $e\mapsto |A_e|$ is computable and computes the halting set $\emptyset^\prime$, yielding a contradiction. Hence the sequence is not uniformly $1$-decidable.
\end{example}

\subsection{Ages and Fra\"iss\'e limits}
\label{subsec:fraisse-background}

We now record the required classical theory of Fra\"iss\'e limits, following Hodges~\cite[\S~7.1]{hodges93}.

For a nonempty set $X$ of elements of a structure $\mathcal{A}$, we write $\langle X\rangle_{\mathcal{A}}$ to denote the smallest substructure of $\mathcal{A}$ containing $X$; the domain of $\langle X\rangle_{\mathcal{A}}$ is obtained by adjoining the constant values and closing under the functions. If $\vec{a}$ lists $X$, we also write $\langle\vec{a}\rangle_{\mathcal{A}}$. For a finite nonempty tuple, the generated domain is
$$
\{t^{\mathcal{A}}(\vec{a}):t\text{ is an }\mathfrak{L}\text{-term in the variables of }\vec{a}\}.
$$

\begin{definition}
The \emph{age} $\Age(\mathcal{A})$ of a structure $\mathcal{A}$ is the class of all finitely generated structures which embed into $\mathcal{A}$. A class is an age if it is the age of some structure.
\end{definition}

We consider ages up to isomorphism.

\begin{definition}
Let $\mathbf{K}$ be a class of finitely generated structures.

\begin{enumerate}
\item The class has the \emph{hereditary property} if every finitely generated substructure of a member of $\mathbf{K}$ is isomorphic to a member of $\mathbf{K}$.

\item The class has the \emph{joint embedding property} if, for every $\mathcal{A},\mathcal{B}\in\mathbf{K}$, some $\mathcal{E}\in\mathbf{K}$ admits embeddings of both $\mathcal{A}$ and $\mathcal{B}$.

\item The class has the \emph{amalgamation property} if, given embeddings $f_i:\mathcal{A}\hookrightarrow\mathcal{B}_i$ for $i<2$ between members of $\mathbf{K}$, there is $\mathcal{E}\in\mathbf{K}$ and there are embeddings $g_i:\mathcal{B}_i\hookrightarrow\mathcal{E}$ for $i<2$ such that
$$
g_0\circ f_0=g_1\circ f_1.
$$
\end{enumerate}
\end{definition}

\begin{definition}
A structure $\mathcal{A}$ is \emph{ultrahomogeneous} if every isomorphism between finitely generated substructures of $\mathcal{A}$ extends to an automorphism of $\mathcal{A}$.

A \emph{Fra\"iss\'e limit} of $\mathbf{K}$ is a countable ultrahomogeneous structure with age $\mathbf{K}$.
\end{definition}

\begin{theorem}[Fra\"iss\'e]
\label{thm:fraisse-classical}
Let $\mathbf{K}$ be a nonempty isomorphism-closed class of finitely generated $\mathfrak{L}$-structures with at most countably many isomorphism types. Then $\mathbf{K}$ has a Fra\"iss\'e limit if and only if it has the hereditary, joint embedding, and amalgamation properties, and the Fra\"iss\'e limit is unique up to isomorphism.
\end{theorem}

The existence assertion and its converse are~\cite[Theorems~7.1.2 and~7.1.7]{hodges93}. A nonempty isomorphism-closed class of finitely generated structures with at most countably many isomorphism types is a \emph{Fra\"iss\'e class} if it has the hereditary, joint embedding, and amalgamation properties.

Fra\"iss\'e limits may be characterised by the following extension property for members of their ages; see~\cite[Lemma~7.1.4]{hodges93}.

\begin{lemma}
\label{lem:fraisse-extension}
If $\mathcal{F}$ is the Fra\"iss\'e limit of a Fra\"iss\'e class $\mathbf{K}$, then, whenever $\mathcal{A}\subseteq\mathcal{B}$ are members of $\mathbf{K}$, every embedding $e:\mathcal{A}\hookrightarrow\mathcal{F}$ extends to an embedding of $\mathcal{B}$ into $\mathcal{F}$. Conversely, a countable structure with age $\mathbf{K}$ satisfying this extension property is isomorphic to $\mathcal{F}$.
\end{lemma}

A complete consistent theory $T$ is \emph{$\aleph_0$-categorical}, or \emph{countably categorical}, if it has exactly one countably infinite model up to isomorphism. An infinite structure $\mathcal{A}$ is said to be $\aleph_0$-categorical, or countably categorical, if its complete theory $\Th(\mathcal{A})$ possesses this property. We remark that uniqueness of a countably infinite Fra\"iss\'e limit among countable ultrahomogeneous structures of the same age does not imply countable categoricity of its theory. If, however, the language is finite and the age is uniformly locally finite, then countable categoricity follows from Theorem~\ref{thm:hodges-axioms}.

\section{Effective Fra\"iss\'e theory}
\label{sec:effective-fraisse}

We establish in Lemma~\ref{lem:term-growth} that, in a finite language, terms of bounded depth provide quantifier-free formulae whose satisfaction at the generators determines the cardinality of a finitely generated substructure. When such a substructure is finite, Lemma~\ref{lem:finite-closure} computes a canonical finite-set index for its domain, and Lemma~\ref{lem:finite-diagrams} describes its isomorphism type by a quantifier-free formula. For classes of finite structures, Proposition~\ref{prop:representation-equivalence} yields the equivalence of computable representability with the existence of a uniformly decidable sequence of representatives covering all isomorphism types.

When $\mathbf{K}$ is a computably representable uniformly locally finite Fra\"iss\'e class, these procedures yield an effective enumeration of Hodges's extension axioms by Proposition~\ref{prop:effective-extension-axioms}, which supply the requirements for the construction in Section~\ref{sec:computable-age}. The embedding axioms from Theorem~\ref{thm:hodges-axioms} require no effective enumeration for this construction, however. Indeed, as every factor belongs to $\mathbf{K}$, these universal sentences are satisfied throughout the sequence and transfer to the cohesive product, ensuring that every finitely generated substructure belongs to the age.

\subsection{Finite generation and bounded-depth terms}
\label{subsec:bounded-depth-terms}

\begin{definition}
A structure is \emph{locally finite} if every finitely generated substructure is finite, and a class of finitely generated structures is locally finite if each of its members is finite.

An isomorphism-closed collection $\mathbf{K}$ of structures in a fixed language is \emph{uniformly locally finite} if, for every $n\geq 1$, there is a finite bound $b_n$ such that $|\langle\vec{a}\rangle_{\mathcal{A}}|\leq b_n$ for every $\mathcal{A}\in\mathbf{K}$ and every $\vec{a}\in A^n$.

A single structure is uniformly locally finite if the same condition holds for all nonempty tuples in that structure.
\end{definition}

Fix a finite language $\mathfrak{L}$. For an $\mathfrak{L}$-term $t$, let $\depth(t)$ denote the maximal nesting depth of function symbols occurring in $t$, so that variables and constants have depth zero, while for a function symbol $f$, we define
$$
\depth(f(t_0,\ldots,t_{\arity(f)-1}))=1+\max_{i<\arity(f)}\depth(t_i),
$$
where $\arity(f)$ denotes the arity of $f$.

For $n\geq 1$ and $s\geq 0$, let
$$
\mathcal{T}_{n,s}=\{t(x_0,\ldots,x_{n-1}):\depth(t)\leq s\}.
$$
Since $\mathfrak{L}$ is finite, each set $\mathcal{T}_{n,s}$ is finite, and a canonical finite-set index for $\mathcal{T}_{n,s}$ is computable uniformly in $n$ and $s$.

We use these terms to express that a tuple generates at least $m$ elements. For $n,m\geq 1$, define
$$
\gamma_{n,m}(\vec{x})\equiv\bigvee_{\substack{t_0,\ldots,t_{m-1}\in\mathcal{T}_{n,m}\\ \&\ t_0<\cdots<t_{m-1}}}\ \bigwedge_{i<j<m}t_i(\vec{x})\neq t_j(\vec{x}),
$$
where terms are ordered by their codes, with empty conjunctions and disjunctions interpreted as $\top$ and $\bot$, respectively.

\begin{lemma}
\label{lem:term-growth}
Let $\mathfrak{L}$ be finite. For every $\mathfrak{L}$-structure $\mathcal{A}$, every $\vec{a}\in A^n$ with $n\geq 1$, and every $m\geq 1$, $\mathcal{A}\models\gamma_{n,m}(\vec{a})$ if and only if $|\langle\vec{a}\rangle_{\mathcal{A}}|\geq m$.
\end{lemma}

\begin{proof}
If $\gamma_{n,m}(\vec{a})$ is satisfied, then $m$ terms have pairwise distinct values at $\vec{a}$, and these values belong to the generated substructure, establishing the forward implication.

For the converse, we establish that if $\vec{a}$ generates a substructure with at least $m$ elements, then $\vec{a}$ generates at least $m$ elements from terms whose depths are at most $m$. Indeed, define
$$
\mathcal{T}_{n,s}^{\mathcal{A}}(\vec{a})=\{t^{\mathcal{A}}(\vec{a}):t\in\mathcal{T}_{n,s}\}.
$$
The set $\mathcal{T}_{n,0}^{\mathcal{A}}(\vec{a})$ contains the entries of $\vec{a}$ and the constant values, and we obtain $\mathcal{T}_{n,s+1}^{\mathcal{A}}(\vec{a})$ by applying every function to tuples from $\mathcal{T}_{n,s}^{\mathcal{A}}(\vec{a})$ and adjoining the resulting values. Thus the sets $\mathcal{T}_{n,s}^{\mathcal{A}}(\vec{a})$ increase to the generated domain of $\langle\vec{a}\rangle_{\mathcal{A}}$.

If $\mathcal{T}_{n,s+1}^{\mathcal{A}}(\vec{a})=\mathcal{T}_{n,s}^{\mathcal{A}}(\vec{a})$, then $\mathcal{T}_{n,s}^{\mathcal{A}}(\vec{a})$ contains the generators and constants and is closed under all functions. Hence it is the whole generated domain, and no later stage adjoins any further element.

Now suppose that the generated domain has at least $m$ elements but $|\mathcal{T}_{n,m}^{\mathcal{A}}(\vec{a})|<m$. If $\mathcal{T}_{n,s}^{\mathcal{A}}(\vec{a})=\mathcal{T}_{n,s+1}^{\mathcal{A}}(\vec{a})$ for some $s<m$, then the generated domain is a subset of $\mathcal{T}_{n,m}^{\mathcal{A}}(\vec{a})$, yielding a contradiction. Hence $\mathcal{T}_{n,0}^{\mathcal{A}}(\vec{a})\subsetneq\cdots\subsetneq\mathcal{T}_{n,m}^{\mathcal{A}}(\vec{a})$, and as $\mathcal{T}_{n,0}^{\mathcal{A}}(\vec{a})$ is nonempty, this yields $|\mathcal{T}_{n,m}^{\mathcal{A}}(\vec{a})|\geq m+1$, contrary to the assumption that $|\mathcal{T}_{n,m}^{\mathcal{A}}(\vec{a})|<m$. Thus, if the generated domain has at least $m$ elements, then $|\mathcal{T}_{n,m}^{\mathcal{A}}(\vec{a})|\geq m$, and we may therefore choose $m$ terms of depth at most $m$ with distinct values at $\vec{a}$. In increasing code order, their inequalities form a satisfied disjunct of $\gamma_{n,m}$.
\end{proof}

\subsection{Computing finitely generated finite substructures}
\label{subsec:finite-closures}

\begin{lemma}
\label{lem:finite-closure}
Let $\mathfrak{L}$ be finite, and let $\mathcal{A}$ be a computable $\mathfrak{L}$-structure. Given a finite nonempty tuple $\vec{a}$ whose generated substructure $\langle\vec{a}\rangle_{\mathcal{A}}$ is finite, one can compute uniformly from $\vec{a}$ and an index for $\mathcal{A}$ a canonical finite-set code for the domain of $\langle\vec{a}\rangle_{\mathcal{A}}$, as well as terms naming each of its elements.
\end{lemma}

\begin{proof}
Let $n=|\vec{a}|$. By Lemma~\ref{lem:term-growth}, for each $m\geq 1$, $\mathcal{A}\models\gamma_{n,m}(\vec{a})$ if and only if $|\langle\vec{a}\rangle_{\mathcal{A}}|\geq m$. Since $\mathcal{A}$ is computable and each formula $\gamma_{n,m}$ is quantifier-free, determining whether $\mathcal{A}\models\gamma_{n,m}(\vec{a})$ is uniformly computable in $n$, $m$, and $\vec{a}$, and the least $m\geq 1$ such that $\mathcal{A}\not\models\gamma_{n,m}(\vec{a})$ satisfies $m=|\langle\vec{a}\rangle_{\mathcal{A}}|+1$. Thus searching for this least $m$ effectively determines $|\langle\vec{a}\rangle_{\mathcal{A}}|$.

It follows from Lemma~\ref{lem:term-growth} that the domain of $\langle\vec{a}\rangle_{\mathcal{A}}$ is precisely the set $\mathcal{T}_{n,m-1}^{\mathcal{A}}(\vec{a})$, from which we compute its canonical finite-set code. Finally, we compute the required list of terms by choosing, for each element of this domain, the least term by code in $\mathcal{T}_{n,m-1}$ that names it.
\end{proof}

\begin{remark}
\label{rem:finite-closure}
For the proof of Lemma~\ref{lem:finite-closure}, it suffices that the functions and constants of $\mathcal{A}$ are computable, since this suffices to determine whether $\mathcal{A}\models\gamma_{n,m}(\vec{a})$. In particular, we do not require that the domain of $\mathcal{A}$ is computable.
\end{remark}

We next describe a finitely generated finite structure by a quantifier-free formula on its generators; see~\cite[Theorem~7.4.1]{hodges93}.

\begin{lemma}
\label{lem:finite-diagrams}
Let $\mathfrak{L}$ be finite, and let $\mathcal{A}$ be a finite computable $\mathfrak{L}$-structure generated by a finite nonempty tuple $\vec{a}$. One can compute uniformly from $\vec{a}$ and an index for $\mathcal{A}$ a quantifier-free formula $\delta_{\mathcal{A},\vec{a}}(\vec{x})$ such that, for every $\mathfrak{L}$-structure $\mathcal{B}$ and tuple $\vec{b}\in B^{|\vec{a}|}$, $\mathcal{B}\models\delta_{\mathcal{A},\vec{a}}(\vec{b})$ if and only if $\vec{a}\mapsto\vec{b}$ extends to an isomorphism $\mathcal{A}\cong\langle\vec{b}\rangle_{\mathcal{B}}$.
\end{lemma}

\begin{proof}
By Lemma~\ref{lem:finite-closure}, compute terms $t_0(\vec{x}),\ldots,t_{\ell-1}(\vec{x})$ naming the distinct elements of $\mathcal{A}$ from $\vec{a}$. We define $\delta_{\mathcal{A},\vec{a}}(\vec{x})$ as the conjunction of the inequalities $t_i(\vec{x})\neq t_k(\vec{x})$ for $i<k<\ell$ together with all $\mathfrak{L}$-formulae satisfied by $\vec{a}$ in $\mathcal{A}$ of the form $x_j=t_k(\vec{x})$ for $j<|\vec{a}|$, $c=t_k(\vec{x})$ for a constant symbol $c$, $f(t_{i_0}(\vec{x}),\ldots,t_{i_{m-1}}(\vec{x}))=t_k(\vec{x})$ for an $m$-ary function symbol $f$, and $R(t_{i_0}(\vec{x}),\ldots,t_{i_{m-1}}(\vec{x}))$ or $\neg R(t_{i_0}(\vec{x}),\ldots,t_{i_{m-1}}(\vec{x}))$ for an $m$-ary relation symbol $R$, where $i_0,\ldots,i_{m-1},k<\ell$.

This formula isolates the quantifier-free type of $\vec{a}$ in $\mathcal{A}$, so that $\mathcal{B}\models\delta_{\mathcal{A},\vec{a}}(\vec{b})$ if and only if $\vec{b}$ realises the same quantifier-free type in $\mathcal{B}$ as $\vec{a}$ does in $\mathcal{A}$. Since $\vec{a}$ generates $\mathcal{A}$ and $\vec{b}$ generates $\langle\vec{b}\rangle_{\mathcal{B}}$, this holds if and only if $\vec{a}\mapsto\vec{b}$ extends to an isomorphism $\mathcal{A}\cong\langle\vec{b}\rangle_{\mathcal{B}}$, as required.
\end{proof}

\subsection{Computably representable classes}
\label{subsec:computably-representable}

We adopt the notion of computable representability as formulated in~\cite[Definition~2.1]{csima11}.

\begin{definition}
\label{def:computably-representable}
Let $\mathbf{K}$ be an isomorphism-closed class of finitely generated structures in a computable language. A \emph{computable representation} of $\mathbf{K}$ is a sequence $((\mathcal{A}_j,\vec{a}_j))_{j\in\omega}$ satisfying the following conditions.

\begin{enumerate}
\item $A_j\subseteq\omega$ and $\vec{a}_j$ is a finite nonempty tuple generating $\mathcal{A}_j$.

\item The sequence $(\vec{a}_j)_{j\in\omega}$ of tuples is computable.

\item The functions, relations, and constants on the structures $\mathcal{A}_j$ are uniformly computable.

\item The structures $\mathcal{A}_j$ belong to $\mathbf{K}$ and cover all of its isomorphism types.
\end{enumerate}

The class $\mathbf{K}$ is \emph{computably representable} if it admits such a representation.
\end{definition}

In general, this formulation guarantees only that the domains are uniformly c.e., since they may be enumerated by evaluating terms on the supplied generators. When $\mathfrak{L}$ is finite and the structures in $\mathbf{K}$ are finite, however, we may uniformly compute canonical finite-set indices for these domains.

\begin{proposition}
\label{prop:representation-equivalence}
Let $\mathfrak{L}$ be finite, and let $\mathbf{K}$ be a nonempty isomorphism-closed class of finite $\mathfrak{L}$-structures. Fix a uniformly decidable sequence $(\mathcal{E}_i)_{i\in\omega}$ of all $\mathfrak{L}$-structures on finite nonempty initial segments of $\omega$, obtained by enumerating all possible functions, relations, and constants on each such domain. The following are equivalent.

\begin{enumerate}
\item $\mathbf{K}$ is computably representable.

\item There exists a uniformly decidable sequence of members of $\mathbf{K}$ covering all of its isomorphism types.

\item The set $\{i:\mathcal{E}_i\in\mathbf{K}\}$ is c.e.
\end{enumerate}
\end{proposition}

\begin{proof}
Suppose first that $\mathbf{K}$ is computably representable, witnessed by a computable representation $((\mathcal{A}_j,\vec{a}_j))_{j\in\omega}$. Since each $\mathcal{A}_j$ is finite and generated by the nonempty tuple $\vec{a}_j$, Lemma~\ref{lem:finite-closure} together with Remark~\ref{rem:finite-closure} implies that a canonical finite-set index for the domain $A_j$ is computable uniformly in $j$. As the functions, relations, and constants on $\mathcal{A}_j$ are uniformly computable, it follows from Proposition~\ref{prop:finite-uniform-decidability} that the sequence $(\mathcal{A}_j)_{j\in\omega}$ is uniformly decidable, as required.

Now suppose that $(\mathcal{A}_j)_{j\in\omega}$ is a uniformly decidable sequence of members of $\mathbf{K}$ covering all of its isomorphism types. Since each domain $A_j$ is nonempty, Proposition~\ref{prop:finite-uniform-decidability} computes its canonical finite-set index, so the finite domains $A_j$ are effectively given uniformly in $j$. Since $\mathfrak{L}$ is finite, determining whether $\mathcal{E}_i\cong\mathcal{A}_j$ is computable uniformly in $i$ and $j$, by testing each bijection between their domains for being an isomorphism. It follows that the set
$$
\{i:\mathcal{E}_i\in\mathbf{K}\}=\{i:(\exists j)\,\mathcal{E}_i\cong\mathcal{A}_j\}
$$
is c.e., establishing the third assertion.

Finally, suppose that the third assertion holds. Since $\mathbf{K}$ is nonempty, there is a total computable function $f$ whose image is $\{i:\mathcal{E}_i\in\mathbf{K}\}$, with repetitions permitted. As the sequence $(\mathcal{E}_i)_{i\in\omega}$ is uniformly decidable, it follows that $(\mathcal{E}_{f(j)})_{j\in\omega}$ is uniformly decidable, and taking $\vec{a}_j$ to list $E_{f(j)}$ in increasing numerical order yields a computable sequence of generating tuples. As the selected structures belong to $\mathbf{K}$ and cover all of its isomorphism types, $((\mathcal{E}_{f(j)},\vec{a}_j))_{j\in\omega}$ is a computable representation of $\mathbf{K}$, completing the proof.
\end{proof}

\begin{corollary}
\label{cor:finite-model-representation}
Let $\mathfrak{L}$ be finite, and let $\Gamma$ be a finite set of $\mathfrak{L}$-sentences with at least one finite model. Then the class of finite models of $\Gamma$ is computably representable and admits a uniformly decidable sequence of representatives covering all of its isomorphism types.
\end{corollary}

\begin{proof}
Let $\mathbf{K}$ be the class of finite models of $\Gamma$, and let $(\mathcal{E}_i)_{i\in\omega}$ be the uniformly decidable sequence from Proposition~\ref{prop:representation-equivalence}. Since $\Gamma$ is finite, determining whether $\mathcal{E}_i\models\Gamma$ is computable uniformly in $i$, so the set
$$
\{i:\mathcal{E}_i\in\mathbf{K}\}=\{i:\mathcal{E}_i\models\Gamma\}
$$
is computable. It follows from Proposition~\ref{prop:representation-equivalence} that $\mathbf{K}$ is computably representable and admits the required uniformly decidable sequence of representatives, as desired.
\end{proof}

\subsection{Extension and embedding axioms}
\label{subsec:hodges-axioms}

Let $\mathfrak{L}$ be finite, and let $\mathbf{K}$ be a uniformly locally finite Fra\"iss\'e class of $\mathfrak{L}$-structures. For $n\geq 1$, consider pairs $(\mathcal{A},\vec{a})$ such that $\mathcal{A}\in\mathbf{K}$ and $\vec{a}\in A^n$ generates $\mathcal{A}$, where two such pairs $(\mathcal{A},\vec{a})$ and $(\mathcal{B},\vec{b})$ are isomorphic if there is an isomorphism from $\mathcal{A}$ onto $\mathcal{B}$ mapping $\vec{a}$ to $\vec{b}$. Since $\mathfrak{L}$ is finite and $\mathbf{K}$ is uniformly locally finite, there are only finitely many isomorphism types of such generated pairs for each fixed $n$.

For each $n\geq 1$, define the embedding axiom
$$
\forall x_0\cdots\forall x_{n-1}\bigvee_{(\mathcal{A},\vec{a})}\delta_{\mathcal{A},\vec{a}}(\vec{x}),
$$
where the disjunction ranges over representatives of the finitely many isomorphism types of pairs $(\mathcal{A},\vec{a})$ with $\vec{a}\in A^n$ generating $\mathcal{A}$. We denote by $T_{\mathrm{emb}}$ the collection of these axioms across all $n\geq 1$.

We next define the extension axioms. Let $\mathcal{B}\in\mathbf{K}$. When $\mathcal{B}$ is generated by a single element $b$, the corresponding extension axiom is $\exists y\,\delta_{\mathcal{B},b}(y)$. When $\mathcal{B}$ is generated by a tuple $\vec{a}b$ of distinct elements, where $\vec{a}$ is nonempty and $b\notin\langle\vec{a}\rangle_{\mathcal{B}}$, let $\mathcal{A}=\langle\vec{a}\rangle_{\mathcal{B}}$ and define the associated extension axiom in prenex form as
\begin{equation}
\label{eq:one-generator-extension-axiom}
\forall\vec{x}\,\exists y\,\bigl(\delta_{\mathcal{A},\vec{a}}(\vec{x})\longrightarrow\delta_{\mathcal{B},\vec{a}b}(\vec{x},y)\bigr).
\end{equation}
Let $T_{\mathrm{ext}}$ consist of these axioms across all isomorphism types of such pairs $(\mathcal{B},b)$ and $(\mathcal{B},\vec{a}b)$.

\begin{theorem}
\label{thm:hodges-axioms}
Let $\mathfrak{L}$ be finite, let $\mathbf{K}$ be a uniformly locally finite Fra\"iss\'e class of $\mathfrak{L}$-structures, and let $\mathcal{F}$ be its countably infinite Fra\"iss\'e limit. Then $T_{\mathrm{ext}}\cup T_{\mathrm{emb}}$ axiomatises $\Th(\mathcal{F})$, and this theory is countably categorical.
\end{theorem}

This is recorded by Hodges~\cite[Theorem~7.4.1]{hodges93}.

For the construction in Section~\ref{sec:computable-age}, we shall require an effective enumeration of $T_{\mathrm{ext}}$, but not an effective enumeration of $T_{\mathrm{emb}}$. We next demonstrate that computable representability yields such an effective enumeration of $T_{\mathrm{ext}}$.

\begin{proposition}
\label{prop:effective-extension-axioms}
Let $\mathfrak{L}$ be finite, and let $\mathbf{K}$ be a computably representable uniformly locally finite Fra\"iss\'e class of $\mathfrak{L}$-structures. Then $T_{\mathrm{ext}}$ admits a computable enumeration $(\psi_i)_{i\in\omega}$, with repetitions permitted, in which each axiom has the form
$$
\psi_i\equiv\forall\vec{x}_i\,\exists y\,\theta_i(\vec{x}_i,y),
$$
where $\theta_i$ is a quantifier-free formula and $\vec{x}_i$ may be empty.
\end{proposition}

\begin{proof}
By Proposition~\ref{prop:representation-equivalence}, fix a uniformly decidable sequence $(\mathcal{A}_j)_{j\in\omega}$ covering all isomorphism types in $\mathbf{K}$. We consider each structure $\mathcal{A}_j$ in turn, enumerating every element $b\in A_j$ to form $\mathcal{B}=\langle b\rangle_{\mathcal{A}_j}$, as well as every nonempty tuple of distinct elements $\vec{a}$ from $A_j$ and element $b\in A_j\setminus\langle\vec{a}\rangle_{\mathcal{A}_j}$ to form $\mathcal{A}=\langle\vec{a}\rangle_{\mathcal{A}_j}$ and $\mathcal{B}=\langle\vec{a}b\rangle_{\mathcal{A}_j}$.

For each element $b\in A_j$, Lemma~\ref{lem:finite-closure} computes the domain of the singly generated substructure $\mathcal{B}=\langle b\rangle_{\mathcal{A}_j}$, and Lemma~\ref{lem:finite-diagrams} computes the quantifier-free formula $\delta_{\mathcal{B},b}(y)$. We then enumerate the axiom $\exists y\,\delta_{\mathcal{B},b}(y)$, which already takes the required form with an empty universal variable block and quantifier-free matrix $\theta(y)\equiv\delta_{\mathcal{B},b}(y)$.

For each nonempty tuple of distinct elements $\vec{a}$ from $A_j$ and each element $b\in A_j\setminus\langle\vec{a}\rangle_{\mathcal{A}_j}$, Lemma~\ref{lem:finite-closure} computes the domains of the generated substructures $\mathcal{A}=\langle\vec{a}\rangle_{\mathcal{A}_j}$ and $\mathcal{B}=\langle\vec{a}b\rangle_{\mathcal{A}_j}$, and Lemma~\ref{lem:finite-diagrams} computes the corresponding quantifier-free formulae $\delta_{\mathcal{A},\vec{a}}(\vec{x})$ and $\delta_{\mathcal{B},\vec{a}b}(\vec{x},y)$. We enumerate the axiom in~\eqref{eq:one-generator-extension-axiom}, whose quantifier-free matrix is
$$
\theta(\vec{x},y)\equiv\bigl(\delta_{\mathcal{A},\vec{a}}(\vec{x})\longrightarrow\delta_{\mathcal{B},\vec{a}b}(\vec{x},y)\bigr).
$$

Every required isomorphism type is realised in some representative $\mathcal{A}_j$, so considering all such generators across the sequence $(\mathcal{A}_j)_{j\in\omega}$ effectively enumerates $T_{\mathrm{ext}}$, as desired.
\end{proof}

\section{Realising Fra\"iss\'e limits as cohesive products of uniformly computable members of their ages}
\label{sec:computable-age}

The principal aim of this section is to establish Theorem~\ref{thm:age-realisation-criterion}, which asserts that for a Fra\"iss\'e class $\mathbf{K}$ of finite structures in a finite language with countably infinite Fra\"iss\'e limit $\mathcal{F}$, there is a uniformly computable sequence of members of $\mathbf{K}$ whose every cohesive product is isomorphic to $\mathcal{F}$ if and only if $\mathbf{K}$ is computably representable and uniformly locally finite.

We first establish the necessity of these conditions. By considering quantifier-free diagrams of finite substructures, we demonstrate in Proposition~\ref{prop:necessary-representation} that a realisation of $\mathcal{F}$ as a cohesive product of a uniformly computable sequence of members of $\mathbf{K}$ implies that $\mathbf{K}$ is computably representable. We then argue that since the realisation of $\mathcal{F}$ as a cohesive product of a single uniformly computable sequence of structures over every cohesive set includes a realisation over a $\Delta_2$ cohesive set, the resulting $\Sigma_1$-recursive saturation ensures, by Corollary~\ref{cor:product-ulf}, that $\mathcal{F}$, and hence $\mathbf{K}$, is uniformly locally finite. In Proposition~\ref{prop:ulf-equivalences}, we record classical equivalences between uniform local finiteness, countable categoricity, and saturation for such Fra\"iss\'e limits.

For sufficiency, we construct a witnessing sequence $(\mathcal{B}_n)_{n\in\omega}$ in Theorem~\ref{thm:sufficient-age-realisation}, arranging to satisfy requirements $R_q$ so that every cohesive product of this sequence satisfies Hodges's extension axioms $T_{\mathrm{ext}}$. Using the computable enumeration of $T_{\mathrm{ext}}$ obtained in Proposition~\ref{prop:effective-extension-axioms}, we supply extension witnesses for tuples of partial computable representatives. By restricting eligibility so that the requirement $R_q$ may act on factor $\mathcal{B}_n$ only when $n>q$, and relying on the persistence of quantifier-free witnesses to ensure that each requirement acts on a given factor at most once, we guarantee that each factor undergoes only finitely many substructure extensions and remains a finite member of $\mathbf{K}$. Assigning sufficiently large labels to newly enumerated elements preserves the uniform computability of the sequence, although the final cardinalities of the factors are not necessarily computable. By allowing each requirement to act on almost all factors, it will follow that every cohesive product satisfies $T_{\mathrm{ext}}$, while the universal embedding axioms $T_{\mathrm{emb}}$ will hold throughout the sequence and transfer directly by effective transfer.

Finally, if $\mathbf{K}$ is computably representable, Corollary~\ref{cor:ulf-realisation-equivalences} establishes that the realisation of $\mathcal{F}$ as a cohesive product of a single uniformly computable sequence of members of the age over every cohesive set is equivalent to its realisation as a cohesive product of a uniformly computable sequence of arbitrary structures over a $\Delta_2$ or co-c.e.\ cohesive set. Since any structure in a relational language is uniformly locally finite, Corollary~\ref{cor:relational-age} records that for finite relational languages, computable representability alone is necessary and sufficient.

\subsection{Necessity of computable representability and uniform local finiteness}
\label{subsec:age-necessity}

\begin{proposition}
\label{prop:necessary-representation}
Let $\mathfrak{L}$ be finite, and let $\mathbf{K}$ be a Fra\"iss\'e class of finite $\mathfrak{L}$-structures with countably infinite Fra\"iss\'e limit $\mathcal{F}$. Suppose that, for some cohesive set $C$ and some uniformly computable sequence $(\mathcal{A}_n)_{n\in\omega}$ of members of $\mathbf{K}$, $\mathcal{F}\cong\prod_C\mathcal{A}_n$. Then $\mathbf{K}$ is computably representable.
\end{proposition}

\begin{proof}
Effectively enumerate all pairs $(n,\vec{a})$ with $n\in\omega$ and $\vec{a}$ a finite nonempty tuple from $A_n$. Since every factor $\mathcal{A}_n$ is finite, Lemma~\ref{lem:finite-closure} computes the domain of $\langle\vec{a}\rangle_{\mathcal{A}_n}$ for each such pair. The inherited functions, relations, and constants are uniformly computable, and the hereditary property places every resulting structure in $\mathbf{K}$. If every isomorphism type in $\mathbf{K}$ occurs in this enumeration, then together with the specified generating tuples, this yields a computable representation.

Indeed, to establish that every isomorphism type occurs, we argue as follows. Let $\mathcal{B}\in\mathbf{K}$ and choose a nonempty generating tuple $\vec{b}$ of length $m$. Since $\mathcal{B}$ embeds into $\mathcal{F}$, the corresponding tuple in the cohesive product has representatives $\vec{\Phi}=(\Phi_0,\ldots,\Phi_{m-1})$ satisfying $\prod_C\mathcal{A}_n\models\delta_{\mathcal{B},\vec{b}}([\vec{\Phi}])$. It follows by effective transfer that $C\subseteq^*\{n:\mathcal{A}_n\models\delta_{\mathcal{B},\vec{b}}(\vec{\Phi}(n))\}$. As $C$ is infinite, there is an index $n$ such that $\mathcal{A}_n\models\delta_{\mathcal{B},\vec{b}}(\vec{\Phi}(n))$, and Lemma~\ref{lem:finite-diagrams} then yields $\langle\vec{\Phi}(n)\rangle_{\mathcal{A}_n}\cong\mathcal{B}$. Hence this generated substructure occurs in the enumeration, and it follows that every isomorphism type in $\mathbf{K}$ is represented, as required.
\end{proof}

We record that, for locally finite structures in a finite language, realisation of parameter-free computable quantifier-free types yields uniform local finiteness.

\begin{proposition}
\label{prop:saturation-ulf}
Let $\mathfrak{L}$ be finite, and let $\mathcal{A}$ be a locally finite $\mathfrak{L}$-structure. If $\mathcal{A}$ realises every parameter-free computable quantifier-free type in finitely many variables, then $\mathcal{A}$ is uniformly locally finite.
\end{proposition}

\begin{proof}
Suppose instead that $\mathcal{A}$ is not uniformly locally finite, and fix $n\geq 1$ such that the cardinalities of its $n$-generated substructures are unbounded. The set
$$
p_n(\vec{x})=\{\gamma_{n,m}(\vec{x}):m\geq 1\}
$$
is a computable set of quantifier-free formulae.

Now let $\Gamma\subseteq p_n$ be finite and nonempty, and let $m_0$ be the largest lower bound occurring in $\Gamma$. By the choice of $n$, there exists an $n$-tuple which generates at least $m_0$ elements, and thus Lemma~\ref{lem:term-growth} establishes that this tuple satisfies every formula in $\Gamma$. Hence $p_n$ is a computable type over $\mathcal{A}$.

By hypothesis, some $\vec{a}$ realises $p_n$. For every $m\geq 1$, we then have $|\langle\vec{a}\rangle_{\mathcal{A}}|\geq m$. Thus $\vec{a}$ generates an infinite substructure, contrary to the hypothesis that $\mathcal{A}$ is locally finite.
\end{proof}

In particular, every locally finite $\Sigma_1$-recursively saturated structure in a finite language is uniformly locally finite.

\begin{corollary}
\label{cor:product-ulf}
Let $\mathfrak{L}$ be finite, let $(\mathcal{A}_n)_{n\in\omega}$ be a uniformly computable sequence of $\mathfrak{L}$-structures, and let $C$ be cohesive. Suppose that $\mathcal{M}=\prod_C\mathcal{A}_n$ is locally finite. If either of the following conditions holds, then $\mathcal{M}$ is uniformly locally finite.

\begin{enumerate}
\item The sequence $(\mathcal{A}_n)_{n\in\omega}$ is uniformly $1$-decidable.

\item The set $C$ is $\Delta_2$.
\end{enumerate}
\end{corollary}

\begin{proof}
Under either hypothesis, Theorem~\ref{thm:effective-saturation} ensures that $\mathcal{M}$ is $\Sigma_1$-recursively saturated, and Proposition~\ref{prop:saturation-ulf} thus yields uniform local finiteness, as required.
\end{proof}

We record the resulting equivalences between uniform local finiteness, countable categoricity, and saturation for Fra\"iss\'e limits. Here $\aleph_0$-saturation denotes the classical property of realising all types over finite parameter sets.

\begin{proposition}
\label{prop:ulf-equivalences}
Let $\mathfrak{L}$ be finite, and let $\mathbf{K}$ be a Fra\"iss\'e class of finite $\mathfrak{L}$-structures with countably infinite Fra\"iss\'e limit $\mathcal{F}$. The following are equivalent.

\begin{enumerate}
\item $\mathbf{K}$ is uniformly locally finite.

\item $\mathcal{F}$ is $\aleph_0$-categorical.

\item $\mathcal{F}$ is $\aleph_0$-saturated.

\item $\mathcal{F}$ is recursively saturated.

\item $\mathcal{F}$ realises every computable quantifier-free type over finite parameter sets from $\mathcal{F}$.
\end{enumerate}

In the fifth assertion, it suffices to consider parameter-free types.
\end{proposition}

\begin{proof}
The implications from the first assertion through the fifth are immediate. Indeed, uniform local finiteness yields countable categoricity by Theorem~\ref{thm:hodges-axioms}, the unique countably infinite model of an $\aleph_0$-categorical theory is $\aleph_0$-saturated by~\cite[\S~10.1, Example~5]{hodges93}, and $\aleph_0$-saturation implies recursive saturation, which in turn implies the realisation of all computable quantifier-free types over finite parameter sets.

Finally, suppose that the fifth assertion holds. Since $\mathcal{F}$ is locally finite, Proposition~\ref{prop:saturation-ulf} establishes that $\mathcal{F}$ is uniformly locally finite. As the proof of Proposition~\ref{prop:saturation-ulf} uses only the parameter-free types $p_n$, we may restrict the fifth assertion to parameter-free types.
\end{proof}

\subsection{Sufficiency of computable representability and uniform local finiteness}
\label{subsec:age-sufficiency}

\begin{theorem}
\label{thm:sufficient-age-realisation}
Let $\mathfrak{L}$ be finite, let $\mathbf{K}$ be a computably representable uniformly locally finite Fra\"iss\'e class of $\mathfrak{L}$-structures, and let $\mathcal{F}$ be its countably infinite Fra\"iss\'e limit. Then there exists a uniformly computable sequence $(\mathcal{B}_n)_{n\in\omega}$ of members of $\mathbf{K}$ such that, for every cohesive set $C$, $\prod_C\mathcal{B}_n\cong\mathcal{F}$.
\end{theorem}

\begin{proof}
As $\mathbf{K}$ is computably representable and uniformly locally finite, Proposition~\ref{prop:representation-equivalence} yields a uniformly decidable sequence $(\mathcal{A}_j)_{j\in\omega}$ covering all isomorphism types in $\mathbf{K}$. By Proposition~\ref{prop:effective-extension-axioms}, fix a computable enumeration $(\psi_i)_{i\in\omega}$ of $T_{\mathrm{ext}}$, written as
$$
\psi_i\equiv\forall\vec{x}_i\,\exists y\,\theta_i(\vec{x}_i,y),
$$
where each $\theta_i$ is a quantifier-free formula. Let $m_i=|\vec{x}_i|$.

For each $n\in\omega$, we construct $\mathcal{B}_n$ in stages, denoting by $\mathcal{B}_{n,s}$ the structure at the end of stage $s$. We arrange that the structures $(\mathcal{B}_{n,s})_{s\in\omega}$ form a substructure chain $\mathcal{B}_{n,0}\subseteq\mathcal{B}_{n,1}\subseteq\mathcal{B}_{n,2}\subseteq\cdots$, whose members belong to $\mathbf{K}$ and are decidable uniformly in $n$ and $s$.

\smallskip

\noindent\emph{Requirements.} Fix an effective enumeration of $\omega^{<\omega}$. If $u$ codes the tuple $(u_0,\ldots,u_{m_i-1})$ of length $m_i$, we write $\vec{\Phi}_u=(\Phi_{u_0},\ldots,\Phi_{u_{m_i-1}})$. We write $\vec{\Phi}_{u,s}(n){\downarrow}$ if $\Phi_{u_k,s}(n){\downarrow}$ for all $k<m_i$, and denote the resulting tuple by $\vec{\Phi}_{u,s}(n)$. When $m_i=0$, the empty tuple is regarded as convergent at every stage. For $q=\langle i,u\rangle$, we define the requirement $R_q$ by the condition that if $[\vec{\Phi}_u]$ is an $m_i$-tuple of elements in any cohesive product $\prod_C\mathcal{B}_n$ of $(\mathcal{B}_n)_{n\in\omega}$ over some cohesive set $C$, then there is a witnessing element $[\Psi]$ in $\prod_C\mathcal{B}_n$ such that $\prod_C\mathcal{B}_n\models\theta_i([\vec{\Phi}_u],[\Psi])$. Indeed, we arrange that
\begin{equation}
\label{eq:factor-requirement}
n>q\ \&\ \vec{\Phi}_u(n){\downarrow}\in B_n^{m_i}\quad\Longrightarrow\quad(\exists b\in B_n)\,\mathcal{B}_n\models\theta_i(\vec{\Phi}_u(n),b).
\end{equation}
Thus $R_q$ is eligible to act on the factor $\mathcal{B}_n$ only if $q<n$, so each factor admits only finitely many eligible requirements, while every fixed requirement is eligible to act on almost all factors. When $u$ codes a tuple of length other than $m_i$, the requirement $R_q$ is vacuously satisfied and never requires attention.

\smallskip

\noindent\emph{The extension search.} To satisfy~\eqref{eq:factor-requirement}, whenever an eligible tuple in some factor lacks a witness for $\theta_i$, we extend that factor to a larger finite member of $\mathbf{K}$ that supplies one. We formulate the effective procedure used during the construction to arrange this extension.

Suppose that $\mathcal{D}\in\mathbf{K}$ and that $\vec{a}\in D^{m_i}$ has no witness for $\theta_i$ in $\mathcal{D}$. We search for a structure $\mathcal{A}_j$, an embedding $h:\mathcal{D}\hookrightarrow\mathcal{A}_j$, and an element $b\in A_j$ such that $\mathcal{A}_j\models\theta_i(h(\vec{a}),b)$.

Since the language and both structures are finite, we may effectively determine whether any candidate map is an embedding, and for every such embedding, we then effectively test the finitely many candidate witnesses in $A_j$ using the quantifier-free matrix $\theta_i$.

To see that the search halts, choose an embedding $e:\mathcal{D}\hookrightarrow\mathcal{F}$. Since $\mathcal{F}\models\psi_i$, there is some $w\in F$ such that $\mathcal{F}\models\theta_i(e(\vec{a}),w)$. If $\vec{v}$ lists $D$, then local finiteness of $\mathcal{F}$ implies that $\mathcal{E}=\langle e(\vec{v})w\rangle_{\mathcal{F}}$ is a finite member of $\mathbf{K}$ containing the image of $e$ and the witness $w$. Since $\theta_i$ is quantifier-free, its truth on this tuple is preserved on passing to $\mathcal{E}$, so a copy $\mathcal{A}_j$ of $\mathcal{E}$ halts the search.

When this search halts during stage $s+1$, effectively define $\mathcal{D}^\prime$ as an isomorphic copy of $\mathcal{A}_j$ via an isomorphism $\iota:\mathcal{A}_j\to\mathcal{D}^\prime$ satisfying $\iota(h(d))=d$ for every $d\in D$, while assigning each element of $A_j\setminus h(D)$ a distinct label strictly greater than $s$ and greater than every label in $D$.
\begin{center}
\begin{tikzcd}[column sep=large, row sep=large]
\mathcal{D} \arrow[r, hook, "h"] \arrow[rd, hook, "\subseteq"'] & \mathcal{A}_j \arrow[d, "\iota"', "\cong"] \\
& \mathcal{D}^\prime
\end{tikzcd}
\end{center}
As $h$ is an embedding and $\iota(h(d))=d$ for all $d\in D$, $\mathcal{D}$ is a substructure of $\mathcal{D}^\prime$, and the element $\iota(b)$ provides the required witness for $\theta_i(\vec{a},y)$ in $\mathcal{D}^\prime$.

\smallskip

\noindent\textbf{Construction.}

\smallskip

Fix $n\in\omega$.

\smallskip

\noindent\emph{Stage $0$.} Let $\mathcal{B}_{n,0}$ be a uniformly computable copy of $\mathcal{A}_n$ on a finite initial segment of $\omega$.

\smallskip

\noindent\emph{Stage $s+1$.} Initially set $\mathcal{D}=\mathcal{B}_{n,s}$. Inspect each eligible requirement $R_q$ with $q<n$ in increasing order of $q$, writing $q=\langle i,u\rangle$. If $u$ codes a tuple of length $m_i$, $\vec{\Phi}_{u,s}(n){\downarrow}=\vec{a}\in D^{m_i}$, and no element $b\in D$ satisfies $\mathcal{D}\models\theta_i(\vec{a},b)$, then $R_q$ requires attention on $\mathcal{B}_n$ and we perform the finite extension search, updating $\mathcal{D}$ to be the resulting structure $\mathcal{D}^\prime$, and proceed to the next eligible requirement. Otherwise, proceed to the next eligible requirement leaving $\mathcal{D}$ unchanged. After inspecting all eligible requirements, define $\mathcal{B}_{n,s+1}=\mathcal{D}$.

Finally, define $\mathcal{B}_n=\bigcup_{s\in\omega}\mathcal{B}_{n,s}$. This completes the construction.

\smallskip

\noindent\textbf{Verification.}

\smallskip

\noindent\emph{The sequence consists of uniformly computable members of $\mathbf{K}$.} Fix $n$. By induction on $s$, every structure $\mathcal{B}_{n,s}$ belongs to $\mathbf{K}$ and each inclusion $\mathcal{B}_{n,s}\subseteq\mathcal{B}_{n,s+1}$ is a substructure extension, with $\mathcal{B}_{n,0}\in\mathbf{K}$ by definition and each proper extension defined as an isomorphic copy of some member of $\mathbf{K}$. Only requirements $R_q$ with $q<n$ are eligible to act on $\mathcal{B}_n$. When such a requirement receives attention at stage $s+1$, it extends the structure to supply a witness for $\theta_i(\vec{\Phi}_u(n),y)$. As $\theta_i$ is quantifier-free, this witness persists in all later structures $\mathcal{B}_{n,t}$ for $t>s$, so $R_q$ never later requires attention and acts on $\mathcal{B}_n$ at most once. It follows that the chain $(\mathcal{B}_{n,s})_{s\in\omega}$ undergoes at most $n$ proper extensions, so there is some stage $s_0$ such that $\mathcal{B}_n=\mathcal{B}_{n,s}$ for all $s\geq s_0$. In particular, $\mathcal{B}_n$ is a finite member of $\mathbf{K}$.

It remains to argue that $(\mathcal{B}_n)_{n\in\omega}$ is uniformly computable. To establish that domain membership is uniformly computable, observe that since every element enumerated at stage $s+1$ receives a label strictly greater than $s$, it follows that $x\in B_n$ if and only if $x\in B_{n,x+1}$. Indeed, if $x$ is enumerated at a later stage $t+1>x+1$, the labelling procedure implies that $x>t\geq x+1$, yielding a contradiction. Since the structures $\mathcal{B}_{n,s}$ are uniformly decidable, this decides membership in $B_n$ uniformly in $n$ and $x$. Now given an $m$-ary relation symbol $R$ and a tuple $\vec{b}\in B_n^m$, we effectively obtain a stage $s$ such that $\vec{b}\in B_{n,s}^m$. As $\mathcal{B}_{n,s}\subseteq\mathcal{B}_n$ is a substructure extension, $\mathcal{B}_n\models R(\vec{b})$ if and only if $\mathcal{B}_{n,s}\models R(\vec{b})$. Similarly, for an $m$-ary function symbol $f$, the closure of $\mathcal{B}_{n,s}$ under functions ensures that $f^{\mathcal{B}_{n,s}}(\vec{b})\in B_{n,s}$, and substructure extension yields $f^{\mathcal{B}_n}(\vec{b})=f^{\mathcal{B}_{n,s}}(\vec{b})$. Finally, the constants retain their initial values from $\mathcal{B}_{n,0}$. Hence $(\mathcal{B}_n)_{n\in\omega}$ is uniformly computable.

\smallskip

\noindent\emph{Every requirement is satisfied.} Fix $q=\langle i,u\rangle$ of compatible tuple length $m_i$ and an index $n>q$, and suppose that $\vec{\Phi}_u(n){\downarrow}\in B_n^{m_i}$. Choose a stage $s$ by which all component computations of $\vec{\Phi}_u(n)$ converge with their values in $B_{n,s}$. At stage $s+1$ of the construction of $\mathcal{B}_n$, the eligible requirement $R_q$ is inspected. If a witness for $\theta_i(\vec{\Phi}_u(n),y)$ is not already present in the structure $\mathcal{D}$ at that instant, then $R_q$ requires attention, and the finite extension search extends $\mathcal{D}$ to supply one. As established above, this witness is preserved under all subsequent substructure extensions and thus remains in $\mathcal{B}_n$. It follows that $\mathcal{B}_n\models\theta_i(\vec{\Phi}_u(n),b)$ for some $b\in B_n$, establishing~\eqref{eq:factor-requirement}.

\smallskip

\noindent\emph{Every cohesive product of $(\mathcal{B}_n)_{n\in\omega}$ models $T_{\mathrm{ext}}$.} Let $C$ be cohesive, set $\mathcal{M}=\prod_C\mathcal{B}_n$, and fix an axiom $\psi_i$ together with an $m_i$-tuple $[\vec{\Phi}_u]$ of elements in $\mathcal{M}$. Since $[\vec{\Phi}_u]$ is an $m_i$-tuple of elements in $\mathcal{M}$ and $C$ is infinite, its representatives satisfy $\vec{\Phi}_u(n){\downarrow}\in B_n^{m_i}$ for almost all $n\in C$ with $n>\langle i,u\rangle$, so it follows by condition~\eqref{eq:factor-requirement} that at each such $n$, there is some $b\in B_n$ satisfying $\mathcal{B}_n\models\theta_i(\vec{\Phi}_u(n),b)$.

Define the partial function $\Psi$ by $\Psi(n)=\mu b\,\bigl[b\in B_n\ \&\ \mathcal{B}_n\models\theta_i(\vec{\Phi}_u(n),b)\bigr]$ on all indices $n$ where $\vec{\Phi}_u(n){\downarrow}\in B_n^{m_i}$, with $\Psi(n)$ undefined otherwise. Since $(\mathcal{B}_n)_{n\in\omega}$ is a uniformly computable sequence of structures, $\Psi$ is a partial computable function. It now follows by the preceding argument that $C\subseteq^*\{n:\mathcal{B}_n\models\theta_i(\vec{\Phi}_u(n),\Psi(n))\}$. Hence $\Psi$ is a representative of an element of $\mathcal{M}$, and effective transfer yields $\mathcal{M}\models\theta_i([\vec{\Phi}_u],[\Psi])$. As the axiom $\psi_i$ and the tuple $[\vec{\Phi}_u]$ were arbitrary, $\mathcal{M}\models T_{\mathrm{ext}}$.

\smallskip

\noindent\emph{Every cohesive product of $(\mathcal{B}_n)_{n\in\omega}$ models $T_{\mathrm{emb}}$.} As each factor $\mathcal{B}_n$ belongs to $\mathbf{K}$ and $\mathbf{K}$ has the hereditary property, every tuple in $\mathcal{B}_n$ generates a substructure in $\mathbf{K}$, so $\mathcal{B}_n\models T_{\mathrm{emb}}$ for all $n\in\omega$. Since $\mathbf{K}$ is uniformly locally finite, each embedding axiom is a universal sentence, and effective transfer yields $\mathcal{M}\models T_{\mathrm{emb}}$.

We have thus established that $\mathcal{M}\models T_{\mathrm{ext}}\cup T_{\mathrm{emb}}$, so Theorem~\ref{thm:hodges-axioms} yields $\mathcal{M}\models\Th(\mathcal{F})$. As this theory has only infinite models and is countably categorical, while $\mathcal{M}$ is at most countable, it follows that $\mathcal{M}\cong\mathcal{F}$. Finally, since the construction of $(\mathcal{B}_n)_{n\in\omega}$ is independent of $C$, it follows that every cohesive product of $(\mathcal{B}_n)_{n\in\omega}$ is isomorphic to $\mathcal{F}$.
\end{proof}

\begin{corollary}
\label{cor:ulf-realisation-equivalences}
Let $\mathfrak{L}$ be finite, let $\mathbf{K}$ be a computably representable Fra\"iss\'e class of finite $\mathfrak{L}$-structures, and let $\mathcal{F}$ be its countably infinite Fra\"iss\'e limit. The following are equivalent.

\begin{enumerate}
\item The class $\mathbf{K}$ is uniformly locally finite.

\item There exists a $\Delta_2$ cohesive set $C$ and a uniformly computable sequence $(\mathcal{A}_n)_{n\in\omega}$ of $\mathfrak{L}$-structures such that $\mathcal{F}\cong\prod_C\mathcal{A}_n$.

\item There exists a co-c.e.\ cohesive set $C$ and a uniformly computable sequence $(\mathcal{A}_n)_{n\in\omega}$ of $\mathfrak{L}$-structures such that $\mathcal{F}\cong\prod_C\mathcal{A}_n$.

\item There is a uniformly computable sequence $(\mathcal{B}_n)_{n\in\omega}$ of members of $\mathbf{K}$ such that, for every cohesive set $C$, $\prod_C\mathcal{B}_n\cong\mathcal{F}$.
\end{enumerate}

In the second and third assertions, the structures $\mathcal{A}_n$ are not required to be finite or to belong to $\mathbf{K}$.
\end{corollary}

\begin{proof}
First observe that a uniformly computable sequence whose every cohesive product is isomorphic to $\mathcal{F}$ witnesses a realisation over a co-c.e.\ cohesive set, and hence over a $\Delta_2$ cohesive set. Now suppose that $\mathcal{F}$ admits a realisation as a cohesive product of a uniformly computable sequence of structures over a $\Delta_2$ cohesive set. Since $\mathcal{F}$ is locally finite, it follows from Corollary~\ref{cor:product-ulf} that $\mathcal{F}$ is uniformly locally finite, and its age $\mathbf{K}$ inherits the same bounds across each tuple length. The remaining implication is precisely Theorem~\ref{thm:sufficient-age-realisation}.
\end{proof}

\subsection{Characterising Fra\"iss\'e limits realisable as cohesive products of uniformly computable members of their ages}
\label{subsec:age-characterisation}

\begin{theorem}
\label{thm:age-realisation-criterion}
Let $\mathfrak{L}$ be finite, and let $\mathbf{K}$ be a Fra\"iss\'e class of finite $\mathfrak{L}$-structures with countably infinite Fra\"iss\'e limit $\mathcal{F}$. There is a uniformly computable sequence $(\mathcal{B}_n)_{n\in\omega}$ of members of $\mathbf{K}$ whose every cohesive product is isomorphic to $\mathcal{F}$ if and only if $\mathbf{K}$ is computably representable and uniformly locally finite.
\end{theorem}

\begin{proof}
If $\mathbf{K}$ is computably representable and uniformly locally finite, then Theorem~\ref{thm:sufficient-age-realisation} immediately supplies the required sequence. Conversely, if such a sequence exists, then Proposition~\ref{prop:necessary-representation} implies that $\mathbf{K}$ is computably representable, and Corollary~\ref{cor:ulf-realisation-equivalences} then yields that $\mathbf{K}$ is uniformly locally finite, as desired.
\end{proof}

\begin{corollary}
\label{cor:relational-age}
Let $\mathfrak{L}$ be finite and relational, and let $\mathbf{K}$ be a Fra\"iss\'e class of finite $\mathfrak{L}$-structures with countably infinite Fra\"iss\'e limit $\mathcal{F}$. Then there is a uniformly computable sequence of members of $\mathbf{K}$ whose every cohesive product is isomorphic to $\mathcal{F}$ if and only if $\mathbf{K}$ is computably representable.
\end{corollary}

\begin{proof}
In a relational language, every finitely generated substructure contains only its generators, so $\mathbf{K}$ is uniformly locally finite. The equivalence then follows immediately from Theorem~\ref{thm:age-realisation-criterion}.
\end{proof}

\section{Realising Fra\"iss\'e limits as cohesive products of uniformly computable sequences of finite structures}
\label{sec:computable-arbitrary}

We now consider Fra\"iss\'e limits arising as cohesive products of uniformly computable sequences of finite structures without requiring that these structures are members of the age of the realised Fra\"iss\'e limit. We establish in Theorem~\ref{thm:universal-sequence} that, in a finite language, there exists a uniformly computable sequence of finite structures that has among its cohesive products every countably infinite uniformly locally finite Fra\"iss\'e limit in that language. In particular, any uniformly locally finite Fra\"iss\'e limit without a computably representable age is realised as a cohesive product of this sequence of factors. We demonstrate in Theorem~\ref{thm:arbitrary-age-separation} that such a Fra\"iss\'e limit exists, thereby establishing the existence of a uniformly locally finite Fra\"iss\'e limit arising as a cohesive product of a uniformly computable sequence of finite structures but not realisable as any cohesive product of any uniformly computable sequence of members of its age.

We subsequently establish in Theorem~\ref{thm:delta2-theory-computable} that every countably infinite uniformly locally finite Fra\"iss\'e limit $\mathcal{F}$ in a finite language whose complete theory is $\Delta_2$ admits a uniformly computable sequence of finite structures whose every cohesive product is isomorphic to $\mathcal{F}$.

\subsection{Constructing uniformly computable finite structures via locally effective extensions along finite witness chains}
\label{subsec:arbitrary-witness-chains}

In Theorem~\ref{thm:sufficient-age-realisation}, the hypothesis of computable representability of $\mathbf{K}$ yields both a computable enumeration of $T_{\mathrm{ext}}$ by Proposition~\ref{prop:effective-extension-axioms} and a uniformly decidable sequence of representatives of $\mathbf{K}$ by Proposition~\ref{prop:representation-equivalence}. The former determines the extension requirements, while the latter guarantees the effectiveness of the extension search. As the realisation of a Fra\"iss\'e limit as a cohesive product of a uniformly computable sequence of finite structures that are not necessarily members of its age does not imply a priori the computable representability of its age, we shall not adopt this as a hypothesis; cf.\ Proposition~\ref{prop:necessary-representation}. In its absence, $T_{\mathrm{ext}}$ is no longer necessarily c.e., nor are we guaranteed the existence of a uniformly decidable sequence of representatives through which to carry out the extension search within $\mathbf{K}$.

We instead consider finite collections of candidate requirements and finite chains of structures along which we shall arrange the effectiveness of candidate extensions. We effectively enumerate all pairs consisting of such a finite collection of candidate requirements and a finite chain of structures, with each successive member of the chain supplying extension witnesses for every extension axiom mentioned in the finite collection of candidate requirements and every tuple of the appropriate length in the preceding member. We shall then establish in Lemma~\ref{lem:finite-witness-chains} that, for every locally finite Fra\"iss\'e limit and every finite collection of requirements arising only from its extension axioms, appropriate chains occur in this enumeration.

Fix a finite language $\mathfrak{L}$, and fix a uniformly decidable sequence $(\mathcal{E}_j)_{j\in\omega}$ of all $\mathfrak{L}$-structures on finite nonempty initial segments of $\omega$, as in Proposition~\ref{prop:representation-equivalence}. For an isomorphism-closed class $\mathbf{K}$ of finite structures, define $I_{\mathbf{K}}=\{j:\mathcal{E}_j\in\mathbf{K}\}$.

We first apply the argument from the proof of Proposition~\ref{prop:effective-extension-axioms} to obtain a computable enumeration of all candidate extension axioms. For each $\mathcal{E}_j$ and each $b\in E_j$ generating $\mathcal{E}_j$, enumerate the sentence $\exists y\,\delta_{\mathcal{E}_j,b}(y)$. For each tuple of distinct elements $\vec{a}b$ generating $\mathcal{E}_j$, where $\vec{a}$ is nonempty and $b\notin\langle\vec{a}\rangle_{\mathcal{E}_j}$, let $\mathcal{A}=\langle\vec{a}\rangle_{\mathcal{E}_j}$ and enumerate the sentence
$$
\forall\vec{x}\,\exists y\,
\bigl(
\delta_{\mathcal{A},\vec{a}}(\vec{x})
\longrightarrow
\delta_{\mathcal{E}_j,\vec{a}b}(\vec{x},y)
\bigr).
$$
That this enumeration is effective follows from Lemmas~\ref{lem:finite-closure} and~\ref{lem:finite-diagrams}. We therefore obtain a computable enumeration
$$
\psi_i\equiv\forall\vec{x}_i\,\exists y\,\theta_i(\vec{x}_i,y),
$$
where $\theta_i$ is quantifier-free and $\vec{x}_i$ may be empty, together with a computable function $g$ such that $\mathcal{E}_{g(i)}$ is the finite structure from which $\psi_i$ was obtained. Let $m_i=|\vec{x}_i|$.

For any Fra\"iss\'e class $\mathbf{K}$ of finite structures, the subcollection $\{\psi_i:\mathcal{E}_{g(i)}\in\mathbf{K}\}$ consists of extension axioms for $\mathbf{K}$ and includes an axiom for every isomorphism type occurring in the definition of $T_{\mathrm{ext}}$. We use these representatives for $T_{\mathrm{ext}}$ throughout this section. In particular, every axiom in this subcollection is satisfied in the Fra\"iss\'e limit of $\mathbf{K}$.

We retain the requirements from Theorem~\ref{thm:sufficient-age-realisation}. Thus every $q=\langle i,u\rangle\in\omega$ indexes a requirement $R_q$, which calls for a witness for $\theta_i$ on $\vec{\Phi}_u$ when $u$ codes a tuple of length $m_i$, and is vacuously satisfied otherwise.

Let $Q$ be a finite set of requirement indices, and let $k=|Q|$. We consider finite substructure chains $\mathcal{H}_0\subseteq\cdots\subseteq\mathcal{H}_k$ whose members are presented on finite initial segments of $\omega$ and that satisfy the condition that for every $t<k$ and every $q=\langle i,u\rangle\in Q$,
\begin{equation}
\label{eq:finite-chain-witnesses}
(\forall\vec{a}\in H_t^{m_i})(\exists b\in H_{t+1})\,
\mathcal{H}_{t+1}\models\theta_i(\vec{a},b).
\end{equation}
When $m_i=0$, the set $H_t^{m_i}$ consists of the single empty tuple, so this condition requires a witness for the existential sentence $\psi_i$. Notice that~\eqref{eq:finite-chain-witnesses} requires that $\mathcal{H}_{t+1}$ provides witnesses for $\psi_i$ on tuples from $\mathcal{H}_t$, rather than all of its own tuples.

The finite chains play the role of the uniformly decidable sequence of representatives of the age in the proof of Theorem~\ref{thm:sufficient-age-realisation} by affording effective extensions. Indeed, once the present structure is identified with $\mathcal{H}_t$, every extension called for by a requirement in $Q$ can be obtained by effectively extending to a copy of $\mathcal{H}_{t+1}$, which is guaranteed to supply the required witnesses by~\eqref{eq:finite-chain-witnesses}.

Fix a computable enumeration $\bigl(Q_j,(\mathcal{H}_{j,t})_{t\leq k_j}\bigr)_{j\in\omega}$, $k_j=|Q_j|$, of all pairs consisting of a finite set $Q_j$ of indices of requirements and a substructure chain $(\mathcal{H}_{j,t})_{t\leq k_j}$ satisfying~\eqref{eq:finite-chain-witnesses} whose members are drawn from the fixed uniformly decidable sequence of all finite $\mathfrak{L}$-structures. Arrange that every such pair is enumerated infinitely often. Note that the structures $\mathcal{H}_{j,t}$ are decidable uniformly in $j$ and $t\leq k_j$.

Whenever the extension axioms mentioned by a finite set of candidate requirements are satisfied in a locally finite structure, chains satisfying~\eqref{eq:finite-chain-witnesses} can be constructed within its age, taking any prescribed member as the initial structure.

\begin{lemma}
\label{lem:finite-witness-chains}
Let $\mathcal{F}$ be locally finite, and let $Q$ be a finite set of indices such that $\mathcal{F}\models\psi_i$ whenever $\langle i,u\rangle\in Q$. If $\mathcal{D}\in\Age(\mathcal{F})$ is presented on a finite initial segment of $\omega$, then there is a chain satisfying~\eqref{eq:finite-chain-witnesses} whose initial member is $\mathcal{D}$ and all of whose members belong to $\Age(\mathcal{F})$.
\end{lemma}

\begin{proof}
Let $k=|Q|$ and fix an embedding of $\mathcal{D}$ into $\mathcal{F}$. We first construct the required chain inside $\mathcal{F}$, taking the image of this embedding as the initial substructure.

Suppose that the finite substructure at step $t<k$ has been constructed. As $\mathcal{F}\models\psi_i$ whenever $\langle i,u\rangle\in Q$, we may choose in $\mathcal{F}$ a witness for $\theta_i$ on each $m_i$-tuple from that substructure. Since there are only finitely many such indices and tuples, only finitely many witnesses are chosen, and adjoining them to the current domain yields a finitely generated substructure whose finiteness is ensured by the local finiteness of $\mathcal{F}$.

As $\theta_i$ is quantifier-free, its satisfaction on each chosen tuple and witness is preserved on passing from $\mathcal{F}$ to this generated substructure, so that each successive pair satisfies~\eqref{eq:finite-chain-witnesses}. After $k$ steps, we relabel the chain onto finite initial segments of $\omega$, first preserving the given labels of $\mathcal{D}$ and successively assigning new labels to the elements introduced at each step. It follows that the inclusions are substructure inclusions and every member of the chain belongs to $\Age(\mathcal{F})$, as required.
\end{proof}

Every such chain appears in the fixed computable enumeration, and thus the pairs $\bigl(Q_j,(\mathcal{H}_{j,t})_{t\leq k_j}\bigr)$ locally take the place of the computable enumeration of $T_{\mathrm{ext}}$ and the uniformly decidable sequence of representatives that Section~\ref{sec:computable-age} obtained from the computable representability of the age. For each $j$, the finite set $Q_j$ specifies candidate extension requirements, while the chain $(\mathcal{H}_{j,t})_{t\leq k_j}$ supplies finite structures containing the witnesses needed to satisfy them.

For every $n,j\in\omega$, we now construct a finite structure $\mathcal{B}_{n,j}$ by adapting the construction from Theorem~\ref{thm:sufficient-age-realisation}, evaluating the partial computable functions at $n$, restricting the eligible requirements to $Q_j$, and taking $\mathcal{H}_{j,0}$ as the initial structure. The search through the uniformly decidable sequence of representatives of the age is replaced by advancing to the next member of the given chain whenever an eligible requirement requires attention. As each requirement acts at most once, the $k_j$ successive extensions in that chain suffice.

\begin{lemma}
\label{lem:finite-chain-construction}
There is a uniformly computable collection $(\mathcal{B}_{n,j})_{n,j\in\omega}$ of finite structures with the following properties for every $n,j\in\omega$.

\begin{enumerate}
\item The structure $\mathcal{B}_{n,j}$ is isomorphic to $\mathcal{H}_{j,t}$ for some $t\leq k_j$.

\item For every $q=\langle i,u\rangle\in Q_j$ of compatible tuple length $m_i$,
\begin{equation}
\label{eq:finite-chain-requirement}
\vec{\Phi}_u(n){\downarrow}\in B_{n,j}^{m_i}\quad\Longrightarrow\quad(\exists b\in B_{n,j})\,\mathcal{B}_{n,j}\models\theta_i(\vec{\Phi}_u(n),b).
\end{equation}
\end{enumerate}
\end{lemma}

\begin{proof}
Fix $n$ and $j$. We construct $\mathcal{B}_{n,j}$ in stages, denoting by $\mathcal{B}_{n,j,s}$ the structure at the end of stage $s$. We arrange that the structures $(\mathcal{B}_{n,j,s})_{s\in\omega}$ form a substructure chain
$$
\mathcal{B}_{n,j,0}\subseteq\mathcal{B}_{n,j,1}\subseteq\mathcal{B}_{n,j,2}\subseteq\cdots,
$$
whose members are decidable uniformly in $n$, $j$, and $s$. We also maintain the current position $t_{n,j,s}\leq k_j$ in the given chain $(\mathcal{H}_{j,t})_{t\leq k_j}$, together with an isomorphism
$$
\iota_{n,j,s}:\mathcal{H}_{j,t_{n,j,s}}\to\mathcal{B}_{n,j,s}.
$$
Thus $t_{n,j,s}$ specifies the member of the given chain to which the current structure is isomorphic.

\smallskip

\noindent\emph{Requirements.} For each $q=\langle i,u\rangle\in Q_j$ of compatible tuple length $m_i$, we require condition~\eqref{eq:finite-chain-requirement} at the fixed index $n$. Thus $R_q$ is eligible to act on $\mathcal{B}_{n,j}$ exactly when $q\in Q_j$, replacing the restriction $q<n$ from Theorem~\ref{thm:sufficient-age-realisation}. There are only finitely many eligible requirements, and a requirement requires attention only when its tuple has converged with values in the current structure and no witness for its quantifier-free matrix is present.

\smallskip

\noindent\emph{Extensions along the chain.} To satisfy~\eqref{eq:finite-chain-requirement}, whenever an eligible tuple lacks a witness, we extend the current structure to a copy of the successive member of the chain. Thus the extension search in Theorem~\ref{thm:sufficient-age-realisation} is replaced here by an effective passage along the supplied finite chain.

Suppose that the current structure is $\mathcal{D}$, with an isomorphism $\iota:\mathcal{H}_{j,t}\to\mathcal{D}$, and that $R_q$, where $q=\langle i,u\rangle\in Q_j$, requires attention on the tuple $\vec{a}=\vec{\Phi}_u(n)$. The chain position is initially zero and is advanced by one only when a requirement acts. Each such action supplies a witness which persists under subsequent substructure extensions, as its matrix is quantifier-free, ensuring that every requirement acts at most once. If position $k_j$ is reached, every requirement in $Q_j$ already has a persistent witness; hence $t<k_j$ whenever an extension is needed.

Let $e:\mathcal{D}\hookrightarrow\mathcal{H}_{j,t+1}$ be the inverse of $\iota$ followed by the inclusion of $\mathcal{H}_{j,t}$ into $\mathcal{H}_{j,t+1}$. When the extension is performed at stage $s+1$, effectively define $\mathcal{D}^\prime$ as an isomorphic copy of $\mathcal{H}_{j,t+1}$ via an isomorphism $\iota^\prime:\mathcal{H}_{j,t+1}\to\mathcal{D}^\prime$ satisfying $\iota^\prime(e(d))=d$ for every $d\in D$, while assigning each element of $H_{j,t+1}\setminus e(D)$ a distinct label strictly greater than $s$ and greater than every label in $D$. Thus $\iota^\prime$ extends $\iota$ on $H_{j,t}$.
\begin{center}
\begin{tikzcd}[column sep=large, row sep=large]
\mathcal{D} \arrow[r, hook, "e"] \arrow[rd, hook, "\subseteq"'] & \mathcal{H}_{j,t+1} \arrow[d, "\iota^\prime"', "\cong"] \\
& \mathcal{D}^\prime
\end{tikzcd}
\end{center}
As $e$ is an embedding and $\iota^\prime(e(d))=d$ for every $d\in D$, the structure $\mathcal{D}$ is a substructure of $\mathcal{D}^\prime$. Moreover, $e(\vec{a})\in H_{j,t}^{m_i}$, so condition~\eqref{eq:finite-chain-witnesses} yields $\mathcal{H}_{j,t+1}\models\exists y\,\theta_i(e(\vec{a}),y)$. Since $\iota^\prime$ is an isomorphism mapping $e(\vec{a})$ to $\vec{a}$, it follows that $\mathcal{D}^\prime\models\exists y\,\theta_i(\vec{a},y)$, supplying the required witness in $\mathcal{D}^\prime$.

\smallskip

\noindent\textbf{Construction.}

\smallskip

\noindent\emph{Stage $0$.} Set $\mathcal{B}_{n,j,0}=\mathcal{H}_{j,0}$ and $t_{n,j,0}=0$, and let $\iota_{n,j,0}$ be the identity map.

\smallskip

\noindent\emph{Stage $s+1$.} Initially set $\mathcal{D}=\mathcal{B}_{n,j,s}$, $t=t_{n,j,s}$, and $\iota=\iota_{n,j,s}$. Inspect each eligible requirement $R_q$ with $q\in Q_j$ in increasing order of $q$, writing $q=\langle i,u\rangle$. If $u$ codes a tuple of length $m_i$, $\vec{\Phi}_{u,s}(n){\downarrow}=\vec{a}\in D^{m_i}$, and no element $b\in D$ satisfies $\mathcal{D}\models\theta_i(\vec{a},b)$, then $R_q$ requires attention on $\mathcal{B}_{n,j}$; we extend $\mathcal{D}$ as described above, updating $\mathcal{D}$ and $\iota$ to the resulting structure $\mathcal{D}^\prime$ and isomorphism $\iota^\prime$, advancing $t$ to $t+1$, and proceeding to the next eligible requirement. Otherwise, proceed to the next eligible requirement leaving $\mathcal{D}$, $t$, and $\iota$ unchanged. After inspecting all eligible requirements, define $\mathcal{B}_{n,j,s+1}=\mathcal{D}$, $t_{n,j,s+1}=t$, and $\iota_{n,j,s+1}=\iota$.

Finally, define $\mathcal{B}_{n,j}=\bigcup_{s\in\omega}\mathcal{B}_{n,j,s}$. This completes the construction.

\smallskip

\noindent\textbf{Verification.}

\smallskip

\noindent\emph{Each structure $\mathcal{B}_{n,j}$ is isomorphic to $\mathcal{H}_{j,t}$ for some $t\leq k_j$, and the collection is computable uniformly in $n$ and $j$.} By induction on $s$, every structure $\mathcal{B}_{n,j,s}$ is isomorphic to $\mathcal{H}_{j,t_{n,j,s}}$ via $\iota_{n,j,s}$, and each inclusion $\mathcal{B}_{n,j,s}\subseteq\mathcal{B}_{n,j,s+1}$ is a substructure extension. Indeed, $\mathcal{B}_{n,j,0}=\mathcal{H}_{j,0}$ by definition, and each proper extension is defined as an isomorphic copy of the next member of the finite chain.

Only requirements $R_q$ with $q\in Q_j$ are eligible to act on $\mathcal{B}_{n,j}$. When such a requirement receives attention at stage $s+1$, the extension supplies a witness for $\theta_i(\vec{\Phi}_u(n),y)$ by~\eqref{eq:finite-chain-witnesses}; as $\theta_i$ is quantifier-free, this witness persists under all subsequent substructure extensions, so $R_q$ never later requires attention and acts on $\mathcal{B}_{n,j}$ at most once. It follows that the chain $(\mathcal{B}_{n,j,s})_{s\in\omega}$ undergoes at most $k_j$ proper extensions, so there is some stage $s_0$ such that $\mathcal{B}_{n,j}=\mathcal{B}_{n,j,s}$ for all $s\geq s_0$. In particular, $\mathcal{B}_{n,j}$ is isomorphic to $\mathcal{H}_{j,t}$ for some $t\leq k_j$, establishing the first assertion.

It remains to argue that the collection is uniformly computable. To establish that domain membership is uniformly computable, observe that every element enumerated at stage $s+1$ receives a label strictly greater than $s$, so $x\in B_{n,j}$ if and only if $x\in B_{n,j,x+1}$. Since the stage structures $\mathcal{B}_{n,j,s}$ are uniformly decidable in $n$, $j$, and $s$, this decides membership in $B_{n,j}$ uniformly in $n$, $j$, and $x$. Now given an $m$-ary relation symbol $R$ and a tuple $\vec{b}\in B_{n,j}^m$, we effectively obtain a stage $s$ such that $\vec{b}\in B_{n,j,s}^m$. As $\mathcal{B}_{n,j,s}\subseteq\mathcal{B}_{n,j}$ is a substructure extension, $\mathcal{B}_{n,j}\models R(\vec{b})$ if and only if $\mathcal{B}_{n,j,s}\models R(\vec{b})$. Similarly, for an $m$-ary function symbol $f$, the closure of $\mathcal{B}_{n,j,s}$ under functions ensures that $f^{\mathcal{B}_{n,j,s}}(\vec{b})\in B_{n,j,s}$, and substructure extension yields $f^{\mathcal{B}_{n,j}}(\vec{b})=f^{\mathcal{B}_{n,j,s}}(\vec{b})$. Finally, the constants retain their initial values from $\mathcal{B}_{n,j,0}$. Hence $(\mathcal{B}_{n,j})_{n,j\in\omega}$ is uniformly computable.

\smallskip

\noindent\emph{Every requirement is satisfied.} Fix $q=\langle i,u\rangle\in Q_j$ of compatible tuple length $m_i$, and suppose that $\vec{\Phi}_u(n){\downarrow}\in B_{n,j}^{m_i}$. Choose a stage $s$ by which all component computations of $\vec{\Phi}_u(n)$ converge with their values in $B_{n,j,s}$. At stage $s+1$, the eligible requirement $R_q$ is inspected. If a witness for $\theta_i(\vec{\Phi}_u(n),y)$ is not already present in the structure $\mathcal{D}$ at that instant, then $R_q$ requires attention, and advancing to a copy of the next member of the given chain supplies one. As established above, this witness is preserved under all subsequent substructure extensions and thus remains in $\mathcal{B}_{n,j}$. It follows that $\mathcal{B}_{n,j}\models\theta_i(\vec{\Phi}_u(n),b)$ for some $b\in B_{n,j}$, establishing~\eqref{eq:finite-chain-requirement}, as required.
\end{proof}

\subsection{A universal uniformly computable sequence of finite structures and a Fra\"iss\'e limit realisable as a cohesive product of a uniformly computable sequence of finite structures but not of any such sequence drawn from its age}
\label{subsec:universal-arbitrary-factors}

Taking the diagonal sequence $(\mathcal{B}_{n,n})_{n\in\omega}$ of the collection from Lemma~\ref{lem:finite-chain-construction} decouples the construction from any prescribed age. Indeed, the collection from Lemma~\ref{lem:finite-chain-construction} is constructed uniformly from the language alone, and as the enumeration $\bigl(Q_j,(\mathcal{H}_{j,t})_{t\leq k_j}\bigr)_{j\in\omega}$ lists every such pair infinitely often, appropriate finite chains for any uniformly locally finite Fra\"iss\'e class $\mathbf{K}$ appear at arbitrarily large indices, allowing $(\mathcal{B}_{n,n})_{n\in\omega}$ to realise the desired Fra\"iss\'e limit over a cohesive set drawn as a subset of those indices.

\begin{theorem}
\label{thm:universal-sequence}
Let $\mathfrak{L}$ be finite. There is a uniformly computable sequence $(\mathcal{A}_n)_{n\in\omega}$ of finite $\mathfrak{L}$-structures such that every countably infinite uniformly locally finite Fra\"iss\'e limit in $\mathfrak{L}$ is isomorphic to $\prod_C\mathcal{A}_n$ for some cohesive set $C$.

Further, for any such Fra\"iss\'e limit with age $\mathbf{K}$, the witnessing cohesive set $C$ may be chosen co-c.e.\ relative to $I_{\mathbf{K}}$, with $\mathcal{A}_n\in\mathbf{K}$ for every $n\in C$.
\end{theorem}

\begin{proof}
Let $(\mathcal{B}_{n,j})_{n,j\in\omega}$ be the uniformly computable collection of finite structures supplied by Lemma~\ref{lem:finite-chain-construction}, and define $\mathcal{A}_n=\mathcal{B}_{n,n}$ for every $n\in\omega$. Thus $(\mathcal{A}_n)_{n\in\omega}$ is a uniformly computable sequence of finite $\mathfrak{L}$-structures whose construction depends only on $\mathfrak{L}$.

Fix a uniformly locally finite Fra\"iss\'e class $\mathbf{K}$ with countably infinite Fra\"iss\'e limit $\mathcal{F}$. For each $m$, define
$$
Q^{(m)}=\{q<m:q=\langle i,u\rangle\ \&\ \mathcal{E}_{g(i)}\in\mathbf{K}\}.
$$
These finite sets are computable relative to $I_{\mathbf{K}}$. Every sentence $\psi_i$ associated with an index in $Q^{(m)}$ is an extension axiom for $\mathbf{K}$ and is thus satisfied in $\mathcal{F}$. Since $\mathbf{K}$ is nonempty, Lemma~\ref{lem:finite-witness-chains} supplies a chain satisfying~\eqref{eq:finite-chain-witnesses} for $Q^{(m)}$, all of whose members belong to $\mathbf{K}$.

Define a strictly increasing sequence $n_0<n_1<\cdots$ recursively by defining $n_0$ to be the least index $n$ satisfying $Q_n=Q^{(0)}$ and $\mathcal{H}_{n,t}\in\mathbf{K}$ for every $t\leq k_n$, and taking $n_m$ for $m>0$ to be the least index $n>n_{m-1}$ satisfying $Q_n=Q^{(m)}$ and $\mathcal{H}_{n,t}\in\mathbf{K}$ for every $t\leq k_n$. Since $Q_n$ and the indices in $(\mathcal{E}_j)_{j\in\omega}$ of $\mathcal{H}_{n,0},\ldots,\mathcal{H}_{n,k_n}$ are computable uniformly in $n$, each search is effective relative to $I_{\mathbf{K}}$, and it terminates as Lemma~\ref{lem:finite-witness-chains} supplies a suitable chain in $\mathbf{K}$ and every such pair occurs infinitely often in the enumeration.

Now the set $X=\{n_m:m\in\omega\}$ is infinite and computable relative to $I_{\mathbf{K}}$. Relativising Theorem~\ref{thm:coce-cohesive} and Remark~\ref{rem:carrier-cohesive}, choose $C\subseteq X$ which is co-c.e.\ relative to $I_{\mathbf{K}}$ and cohesive for the sets c.e.\ relative to $I_{\mathbf{K}}$. In particular, $C$ is cohesive in the ordinary sense.

By Lemma~\ref{lem:finite-chain-construction}, each $\mathcal{A}_{n_m}$ is isomorphic to a member of its corresponding chain in $\mathbf{K}$, so $\mathcal{A}_{n_m}\in\mathbf{K}$ for every $m$ and hence $\mathcal{A}_n\in\mathbf{K}$ for every $n\in C$. Let $\mathcal{M}=\prod_C\mathcal{A}_n$. As each factor $\mathcal{A}_n$ with $n\in C$ belongs to $\mathbf{K}$ and $\mathbf{K}$ has the hereditary property, every tuple in $\mathcal{A}_n$ generates a substructure in $\mathbf{K}$, so $\mathcal{A}_n\models T_{\mathrm{emb}}$ for all $n\in C$. Since $\mathbf{K}$ is uniformly locally finite, each embedding axiom is a universal sentence, and effective transfer yields $\mathcal{M}\models T_{\mathrm{emb}}$.

We next verify that $\mathcal{M}\models T_{\mathrm{ext}}$. Fix $i$ with $\mathcal{E}_{g(i)}\in\mathbf{K}$, let $[\vec{\Phi}_u]$ be an $m_i$-tuple from $\mathcal{M}$, and let $q=\langle i,u\rangle$. As $q\in Q^{(m)}=Q_{n_m}$ for every $m>q$, it follows that $R_q$ is among the requirements for almost every index in $C$. The tuple $\vec{\Phi}_u(n)$ converges with values in the factor for almost all $n\in C$, and~\eqref{eq:finite-chain-requirement} guarantees that at almost every such index there exists a witness $b\in A_n$ satisfying $\mathcal{A}_n\models\theta_i(\vec{\Phi}_u(n),b)$. As in the proof of Theorem~\ref{thm:sufficient-age-realisation}, define the partial function $\Psi$ by $\Psi(n)=\mu b\,\bigl[b\in A_n\ \&\ \mathcal{A}_n\models\theta_i(\vec{\Phi}_u(n),b)\bigr]$ on all indices $n$ where $\vec{\Phi}_u(n){\downarrow}\in A_n^{m_i}$, with $\Psi(n)$ undefined otherwise. Since $(\mathcal{A}_n)_{n\in\omega}$ is a uniformly computable sequence of structures and $\theta_i$ is quantifier-free, $\Psi$ is a partial computable function. It follows by the preceding argument that $C\subseteq^*\{n:\mathcal{A}_n\models\theta_i(\vec{\Phi}_u(n),\Psi(n))\}$, so $\Psi$ is a representative of an element of $\mathcal{M}$ and effective transfer yields $\mathcal{M}\models\theta_i([\vec{\Phi}_u],[\Psi])$. Since $[\vec{\Phi}_u]$ and $i$ with $\mathcal{E}_{g(i)}\in\mathbf{K}$ were arbitrary, $\mathcal{M}\models T_{\mathrm{ext}}\cup T_{\mathrm{emb}}$, so Theorem~\ref{thm:hodges-axioms} yields $\mathcal{M}\models\Th(\mathcal{F})$ and countable categoricity gives $\mathcal{M}\cong\mathcal{F}$. As $C$ was chosen co-c.e.\ relative to $I_{\mathbf{K}}$ with $\mathcal{A}_n\in\mathbf{K}$ for every $n\in C$, this completes the proof.
\end{proof}

\begin{corollary}
\label{cor:relational-universal-sequence}
Let $\mathfrak{L}$ be finite and relational. There is a uniformly computable sequence $(\mathcal{A}_n)_{n\in\omega}$ of finite $\mathfrak{L}$-structures such that every countably infinite Fra\"iss\'e limit in $\mathfrak{L}$ is isomorphic to $\prod_C\mathcal{A}_n$ for some cohesive set $C$.
\end{corollary}

\begin{proof}
Since every Fra\"iss\'e class in a finite relational language is uniformly locally finite, the assertion follows from Theorem~\ref{thm:universal-sequence}.
\end{proof}

While Theorem~\ref{thm:universal-sequence} imposes no effectiveness condition on the age, Proposition~\ref{prop:necessary-representation} establishes that any locally finite Fra\"iss\'e limit in a finite language arising as a cohesive product of a uniformly computable sequence of members of its age necessarily has a computably representable age. The following theorem provides a Fra\"iss\'e limit that arises as a cohesive product of a uniformly computable sequence of finite structures but cannot be realised as a cohesive product of any uniformly computable sequence of members of its age.

\begin{theorem}
\label{thm:arbitrary-age-separation}
There exists a countably infinite Fra\"iss\'e limit in a finite relational language that arises as a cohesive product of a uniformly computable sequence of finite structures, yet is not realisable as a cohesive product of any uniformly computable sequence of members of its age.
\end{theorem}

\begin{proof}
Let $\mathfrak{L}=\{R,S\}$ consist of two binary relation symbols, and fix a non-c.e.\ set $X\subseteq\omega$. For each $i\in\omega$, let $\mathcal{G}_i$ have $i+4$ vertices, with $R$ interpreted as the complete irreflexive graph on all vertices and $S$ interpreted as a chordless cycle of length $i+4$.

The structures $\mathcal{G}_i$ form an embedding antichain. Indeed, if $\mathcal{G}_i$ embeds into $\mathcal{G}_j$, then comparing cardinalities gives $i\leq j$. If $i<j$, then the image of the embedding yields an isomorphic copy of the $S$-cycle of $\mathcal{G}_i$ as a proper induced subgraph of the $S$-cycle of $\mathcal{G}_j$; however, every proper induced subgraph of a chordless cycle is acyclic, yielding a contradiction. Hence $i=j$.

Let $\mathbf{K}$ consist of all finite $\mathfrak{L}$-structures $\mathcal{A}$ in which $R$ and $S$ are symmetric and irreflexive and, for all $i\in\omega$, if $\mathcal{G}_i$ embeds into $\mathcal{A}$, then $i\in X$. Thus the structures $\mathcal{G}_i$ with $i\notin X$ are forbidden as induced substructures.

The hereditary property is immediate. For joint embedding, the disjoint union of $\mathcal{B}_0,\mathcal{B}_1\in\mathbf{K}$ introduces no $R$-edges or $S$-edges between $B_0$ and $B_1$, so by the completeness of $R$ on $\mathcal{G}_i$, any copy of $\mathcal{G}_i$ in the union lies wholly in $\mathcal{B}_0$ or in $\mathcal{B}_1$, placing the union in $\mathbf{K}$. For amalgamation, given embeddings of $\mathcal{A}\in\mathbf{K}$ into $\mathcal{B}_0,\mathcal{B}_1\in\mathbf{K}$, we may assume that $\mathcal{A}$ is a common substructure with $B_0\cap B_1=A$ and form the free amalgam on $B_0\cup B_1$ with no $R$-edges or $S$-edges between $B_0\setminus A$ and $B_1\setminus A$. Since no $R$-edge joins $B_0\setminus A$ to $B_1\setminus A$, the same completeness of $R$ ensures that any copy of $\mathcal{G}_i$ in the amalgam lies wholly in $\mathcal{B}_0$ or in $\mathcal{B}_1$, so the amalgam belongs to $\mathbf{K}$.

Thus $\mathbf{K}$ is a Fra\"iss\'e class. It contains structures of every positive finite cardinality with both relations empty, so its Fra\"iss\'e limit $\mathcal{F}$ is countably infinite, and Corollary~\ref{cor:relational-universal-sequence} yields the realisability of $\mathcal{F}$ as a cohesive product of a uniformly computable sequence of finite structures.

By the embedding antichain property, $\mathcal{G}_i\in\mathbf{K}$ if and only if $i\in X$. Indeed, if $i\in X$, then any forbidden $\mathcal{G}_j$ has $j\neq i$ and thus does not embed into $\mathcal{G}_i$, so $\mathcal{G}_i\in\mathbf{K}$. If $i\notin X$, the identity embedding of $\mathcal{G}_i$ into itself demonstrates that $\mathcal{G}_i\notin\mathbf{K}$.

Presenting each $\mathcal{G}_i$ uniformly on $\{0,\ldots,i+3\}$ yields a computable function $f$ such that $\mathcal{E}_{f(i)}\cong\mathcal{G}_i$ for every $i$. If $\mathbf{K}$ is computably representable, then Proposition~\ref{prop:representation-equivalence} implies that $I_{\mathbf{K}}$ is c.e., and since $i\in X$ if and only if $f(i)\in I_{\mathbf{K}}$, it follows that $X$ is c.e., yielding a contradiction. Hence $\mathbf{K}$ is not computably representable.

Inasmuch as any realisation of $\mathcal{F}$ as a cohesive product of a uniformly computable sequence of members of $\mathbf{K}$ necessitates the computable representability of $\mathbf{K}$ by Proposition~\ref{prop:necessary-representation}, it follows that $\mathcal{F}$ admits no such realisation.
\end{proof}

\subsection{Realising Fra\"iss\'e limits with \texorpdfstring{$\Delta_2$}{Delta-2} theories as cohesive products of uniformly computable sequences of finite structures}
\label{subsec:delta2-theory}

While Theorem~\ref{thm:universal-sequence} realises each countably infinite uniformly locally finite Fra\"iss\'e limit over a suitably chosen cohesive set, we now consider when there exists a uniformly computable sequence of finite structures whose every cohesive product is isomorphic to the Fra\"iss\'e limit. Without assuming computable representability of the age, we establish that it suffices for the complete theory of the Fra\"iss\'e limit to be $\Delta_2$.

\begin{theorem}
\label{thm:delta2-theory-computable}
Let $\mathfrak{L}$ be finite, and let $\mathcal{F}$ be a countably infinite uniformly locally finite Fra\"iss\'e limit in $\mathfrak{L}$. If $\Th(\mathcal{F})$ is $\Delta_2$, then there is a uniformly computable sequence of finite $\mathfrak{L}$-structures whose every cohesive product is isomorphic to $\mathcal{F}$.
\end{theorem}

\begin{proof}
Fix a bijective effective coding $\ulcorner\cdot\urcorner$ of all $\mathfrak{L}$-sentences. By Lemma~\ref{lem:limit-lemma}, fix a total computable function $f:\omega^2\to\{0,1\}$ such that, for every sentence $\chi$,
$$
\lim_{s\to\infty}f(\ulcorner\chi\urcorner,s)=
\begin{cases}
1&\text{if }\chi\in\Th(\mathcal{F}),\\
0&\text{if }\chi\notin\Th(\mathcal{F}).
\end{cases}
$$

Recall the fixed computable enumeration $\bigl(Q_j,(\mathcal{H}_{j,t})_{t\leq k_j}\bigr)_{j\in\omega}$ from Subsection~\ref{subsec:arbitrary-witness-chains}, where $k_j=|Q_j|$. At stage $s$, we define $\mathcal{A}_s=\mathcal{B}_{s,j_s}$ by effectively choosing an index $j_s\leq s$ whose associated pair $\bigl(Q_{j_s},(\mathcal{H}_{j_s,t})_{t\leq k_{j_s}}\bigr)$ maximises initial agreement with the present approximation to $\Th(\mathcal{F})$ across both its universal theory and the corresponding extension requirements. Universal sentences satisfied by $\mathcal{H}_{j,k_j}$ are inherited by $\mathcal{B}_{s,j}$, while extension requirements included in $Q_j$ guarantee the presence of witnesses in $\mathcal{B}_{s,j}$ by Lemma~\ref{lem:finite-chain-construction}. Since the approximation at stage $s$ is not necessarily consistent, a search for a candidate pair simultaneously satisfying the universal sentences and mentioning the extension requirements currently assigned value $1$ is not guaranteed to halt. Thus we restrict attention to the candidates indexed by $j\leq s$ and effectively select an index maximising a common length $\ell\leq s$ of initial agreement along both components. Specifically, for each $j\leq s$, let $\ell_s^{(j)}$ be the greatest $\ell\leq s$ satisfying the following two conditions.

\begin{enumerate}
\item The structure $\mathcal{H}_{j,k_j}$ satisfies every universal sentence $\chi$ with $\ulcorner\chi\urcorner<\ell$ and $f(\ulcorner\chi\urcorner,s)=1$.

\item Every $q=\langle i,u\rangle<\ell$ with $f(\ulcorner\psi_i\urcorner,s)=1$ is an element of $Q_j$.
\end{enumerate}

Define
$$
\ell_s=\max_{j\leq s}\ell_s^{(j)},\qquad j_s=\min\{j\leq s:\ell_s^{(j)}=\ell_s\},
$$
and set $\mathcal{A}_s=\mathcal{B}_{s,j_s}$. The sequence $(j_s)_{s\in\omega}$ is computable, so it follows from Lemma~\ref{lem:finite-chain-construction} that $(\mathcal{A}_s)_{s\in\omega}$ is a uniformly computable sequence of finite structures.

We claim that $\lim_{s\to\infty}\ell_s=\infty$. Indeed, fix $\ell$, and let
$$
Q=\{q<\ell:q=\langle i,u\rangle\ \&\ \mathcal{F}\models\psi_i\}.
$$
Since $\Age(\mathcal{F})$ is nonempty, Lemma~\ref{lem:finite-witness-chains} supplies a chain for $Q$ all of whose members belong to $\Age(\mathcal{F})$ and hence satisfy every universal sentence true in $\mathcal{F}$. Let $j$ be an index for this pair in the fixed enumeration.

As there are only finitely many universal sentences $\chi$ with $\ulcorner\chi\urcorner<\ell$ and requirement indices $q=\langle i,u\rangle<\ell$, choose a stage $s_0$ such that, for all $s\geq s_0$, the values $f(\ulcorner\chi\urcorner,s)$ and $f(\ulcorner\psi_i\urcorner,s)$ have attained their limits. At every stage $s\geq\max\{s_0,j,\ell\}$, this candidate satisfies both conditions for $\ell$, so $\ell_s\geq\ell_s^{(j)}\geq\ell$, proving the claim.

Let $\chi$ be a universal sentence satisfied in $\mathcal{F}$. For every sufficiently large $s$, we have $\ell_s>\ulcorner\chi\urcorner$ and $f(\ulcorner\chi\urcorner,s)=1$, so the first condition yields $\mathcal{H}_{j_s,k_{j_s}}\models\chi$. By Lemma~\ref{lem:finite-chain-construction}, $\mathcal{A}_s$ is isomorphic to $\mathcal{H}_{j_s,t}$ for some $t\leq k_{j_s}$. This structure is a substructure of $\mathcal{H}_{j_s,k_{j_s}}$, and universal sentences are preserved under substructures. Hence $\mathcal{A}_s\models\chi$ for all sufficiently large $s$.

Similarly, for every $q=\langle i,u\rangle$ of compatible tuple length $m_i$ with $\mathcal{F}\models\psi_i$, we have $\ell_s>q$ and $f(\ulcorner\psi_i\urcorner,s)=1$ for all sufficiently large $s$. The second condition thus yields $q\in Q_{j_s}$ for all such $s$, so~\eqref{eq:finite-chain-requirement} holds for this requirement in $\mathcal{A}_s$ for all sufficiently large $s$.

Now fix a cohesive set $C$ and let $\mathcal{M}=\prod_C\mathcal{A}_s$. Each axiom in $T_{\mathrm{emb}}$ is universal and satisfied in $\mathcal{F}$, so effective transfer yields $\mathcal{M}\models T_{\mathrm{emb}}$. We now verify that $\mathcal{M}\models T_{\mathrm{ext}}$. Every axiom in $T_{\mathrm{ext}}$ occurs as some sentence $\psi_i$, and given any tuple of representatives of length $m_i$, the index of the associated requirement is an element of $Q_{j_s}$ for all sufficiently large $s$. The witness search in the proof of Theorem~\ref{thm:universal-sequence}, together with~\eqref{eq:finite-chain-requirement}, thus supplies a witness in $\mathcal{M}$.

Thus Theorem~\ref{thm:hodges-axioms} yields $\mathcal{M}\models\Th(\mathcal{F})$, and since this theory has only infinite models and is countably categorical, while $\mathcal{M}$ is at most countable, it follows that $\mathcal{M}\cong\mathcal{F}$. As the construction of $(\mathcal{A}_s)_{s\in\omega}$ is independent of $C$, every cohesive product of $(\mathcal{A}_s)_{s\in\omega}$ is isomorphic to $\mathcal{F}$, as required.
\end{proof}

\section{Cohesive products of uniformly decidable sequences of finite structures}
\label{sec:decidable-realisations}

While the constructions in Sections~\ref{sec:computable-age} and~\ref{sec:computable-arbitrary} supply witnesses for $T_{\mathrm{ext}}$ on partial computable representatives, Theorem~\ref{thm:transfer} establishes full effective transfer for all first-order formulae for cohesive products of uniformly decidable sequences of structures. Hence, if a cohesive product of a uniformly decidable sequence models any first-order theory, every finite subset of that theory is necessarily satisfied by almost all factors indexed along the cohesive set, thereby introducing finite satisfiability conditions absent from the preceding constructions. We consider these finite satisfiability conditions for complete theories and their countable models.

In Subsection~\ref{subsec:decidable-fraisse-age}, we consider those Fra\"iss\'e limits arising as cohesive products whose factors are members of the age of the arising Fra\"iss\'e limit. We record in Lemma~\ref{lem:finite-axiom-search} that for any c.e.\ set of sentences $\Gamma$, finite satisfiability of $\Gamma$ in an isomorphism-closed class $\mathbf{K}$ of finite structures admitting a uniformly decidable sequence of representatives covering all of its isomorphism types directly yields a uniformly decidable sequence of members of $\mathbf{K}$ whose every cohesive product models $\Gamma$. We then establish in Theorem~\ref{thm:decidable-fraisse-age} that for a computably representable locally finite Fra\"iss\'e class $\mathbf{K}$ in a finite language with countably infinite Fra\"iss\'e limit $\mathcal{F}$, the existence of a uniformly decidable sequence of members of $\mathbf{K}$ at least one of whose cohesive products is isomorphic to $\mathcal{F}$, and the existence of such a sequence whose every cohesive product is isomorphic to $\mathcal{F}$, are each equivalent to the uniform local finiteness of $\mathbf{K}$ together with finite satisfiability of $\Th(\mathcal{F})$ in $\mathbf{K}$.

In Subsection~\ref{subsec:pseudofinite}, we consider arbitrary complete consistent theories $T$ in a finite language $\mathfrak{L}$, characterising those theories admitting models realised as cohesive products whose factors are selected from an isomorphism-closed class $\mathbf{K}$ of finite $\mathfrak{L}$-structures. We establish in Theorem~\ref{thm:relative-pseudofinite} that the existence of a uniformly decidable sequence of members of $\mathbf{K}$ with at least one cohesive product that models $T$ is equivalent to the existence of a uniformly decidable sequence of members of $\mathbf{K}$ such that every finite subset of $T$ is satisfied by some member of this sequence, in which case the witnessing cohesive set may be chosen co-c.e.\ relative to $T$. Requiring that every cohesive product of such a sequence models $T$ imposes precisely the further condition that $T$ is $\Delta_2$, and this remains equivalent if one considers only the cohesive products over co-c.e.\ cohesive sets. When $\mathbf{K}$ is the class of all finite $\mathfrak{L}$-structures, this yields Corollary~\ref{cor:pseudofinite-realisation}, where finite satisfiability in $\mathbf{K}$ amounts exactly to the pseudofiniteness of $T$. We then consider the finite model and finite submodel properties for countably categorical $\mathfrak{L}$-structures.

In Subsection~\ref{subsec:decidable-fraisse-arbitrary}, we return to Fra\"iss\'e limits. Proposition~\ref{prop:limit-theory-delta2} establishes that the complete theory of a countably infinite Fra\"iss\'e limit in a finite language is $\Delta_2$ whenever its age is computably representable and uniformly locally finite, and for a computably representable locally finite Fra\"iss\'e class in a finite language with a countably infinite Fra\"iss\'e limit, Corollary~\ref{cor:decidable-fraisse-arbitrary} then gives the counterpart to Theorem~\ref{thm:decidable-fraisse-age} for arbitrary finite factors, replacing finite satisfiability in the age with pseudofiniteness.

\subsection{Realising Fra\"iss\'e limits as cohesive products of uniformly decidable members of their ages}
\label{subsec:decidable-fraisse-age}

We first consider the realisation of a countably infinite Fra\"iss\'e limit $\mathcal{F}$ of a computably representable uniformly locally finite Fra\"iss\'e class $\mathbf{K}$ in a finite language as a cohesive product of a uniformly decidable sequence of members of $\mathbf{K}$.

By Theorem~\ref{thm:hodges-axioms}, the complete theory $\Th(\mathcal{F})$ is axiomatised by $T_{\mathrm{ext}}\cup T_{\mathrm{emb}}$. As every member of $\mathbf{K}$ satisfies $T_{\mathrm{emb}}$, the finite satisfiability of $\Th(\mathcal{F})$ in $\mathbf{K}$ is equivalent to the finite satisfiability of the extension axioms $T_{\mathrm{ext}}$ in $\mathbf{K}$. Since $T_{\mathrm{ext}}$ is c.e.\ by Proposition~\ref{prop:effective-extension-axioms}, this permits a direct search for models of its finite initial segments.

We first record this search procedure for arbitrary c.e.\ sets of sentences. We remark that this procedure does not require that the c.e.\ set of sentences axiomatises a complete theory.

\begin{lemma}
\label{lem:finite-axiom-search}
Let $\mathfrak{L}$ be finite, let $\mathbf{K}$ be an isomorphism-closed class of finite $\mathfrak{L}$-structures with a uniformly decidable sequence of representatives covering all of its isomorphism types, and let $\Gamma$ be a c.e.\ set of $\mathfrak{L}$-sentences. Suppose that every finite subset of $\Gamma$ has a model in $\mathbf{K}$. Then there is a uniformly decidable sequence of members of $\mathbf{K}$ whose every cohesive product models $\Gamma$.
\end{lemma}

\begin{proof}
Fix an effective enumeration of $\Gamma$, and let $\Gamma_s$ be the finite set enumerated by stage $s$. At stage $s$, search the sequence of representatives for the first structure $\mathcal{A}_s$ satisfying $\Gamma_s$. As the sequence of representatives is uniformly decidable, this search is effective, and since every finite subset of $\Gamma$ has a model in $\mathbf{K}$, it is guaranteed to halt. It follows that the selected structures form a uniformly decidable sequence $(\mathcal{A}_s)_{s\in\omega}$.

Fix $\phi\in\Gamma$. Once $\phi$ is enumerated at some stage $s_0$, $\phi\in\Gamma_t$ and thus $\mathcal{A}_t\models\phi$ for all $t\geq s_0$. In particular, if $C$ is any cohesive set, then $\mathcal{A}_t\models\phi$ for all $t\in C$ with $t\geq s_0$. As $(\mathcal{A}_s)_{s\in\omega}$ is uniformly decidable, it follows by effective transfer that $\prod_C\mathcal{A}_s\models\phi$.
\end{proof}

We now characterise the Fra\"iss\'e limits of computably representable locally finite Fra\"iss\'e classes in finite languages that arise as cohesive products of uniformly decidable sequences of members of their ages.

\begin{theorem}
\label{thm:decidable-fraisse-age}
Let $\mathfrak{L}$ be finite, let $\mathbf{K}$ be a computably representable Fra\"iss\'e class of finite $\mathfrak{L}$-structures, and let $\mathcal{F}$ be its countably infinite Fra\"iss\'e limit. The following are equivalent.

\begin{enumerate}
\item There is a uniformly decidable sequence of members of $\mathbf{K}$ at least one of whose cohesive products is isomorphic to $\mathcal{F}$.

\item $\mathbf{K}$ is uniformly locally finite, and every finite subset of $\Th(\mathcal{F})$ has a model in $\mathbf{K}$.

\item There is a uniformly decidable sequence of members of $\mathbf{K}$ whose every cohesive product is isomorphic to $\mathcal{F}$.
\end{enumerate}
\end{theorem}

\begin{proof}
The third assertion immediately implies the first.

To see that the first assertion implies the second, suppose that $(\mathcal{A}_n)_{n\in\omega}$ is a uniformly decidable sequence of members of $\mathbf{K}$ such that $\prod_C\mathcal{A}_n\cong\mathcal{F}$ for some cohesive set $C$. By Theorem~\ref{thm:effective-saturation}, the cohesive product $\prod_C\mathcal{A}_n$ is recursively saturated. Since it is isomorphic to $\mathcal{F}$, it is locally finite, so Proposition~\ref{prop:saturation-ulf} implies that $\mathcal{F}$ is uniformly locally finite, and its age $\mathbf{K}$ inherits the same finite bounds across each tuple length.

Now let $\Gamma\subseteq\Th(\mathcal{F})$ be finite. Then $\prod_C\mathcal{A}_n\models\Gamma$, and effective transfer yields $C\subseteq^*\{n:\mathcal{A}_n\models\Gamma\}$. Since $C$ is infinite, there is some factor $\mathcal{A}_n\in\mathbf{K}$ such that $\mathcal{A}_n\models\Gamma$, and it follows that every finite subset of $\Th(\mathcal{F})$ has a model in $\mathbf{K}$, establishing the second assertion.

We next show that the second assertion implies the third. Suppose that the second assertion holds. As $T_{\mathrm{ext}}\subseteq\Th(\mathcal{F})$, it follows by hypothesis that every finite subset of $T_{\mathrm{ext}}$ has a model in $\mathbf{K}$. Further, Proposition~\ref{prop:effective-extension-axioms} yields a computable enumeration $(\psi_i)_{i\in\omega}$ of $T_{\mathrm{ext}}$, and Proposition~\ref{prop:representation-equivalence} supplies a uniformly decidable sequence of representatives covering all isomorphism types in $\mathbf{K}$. Applying Lemma~\ref{lem:finite-axiom-search} to $T_{\mathrm{ext}}$ thus furnishes a uniformly decidable sequence $(\mathcal{A}_s)_{s\in\omega}$ of members of $\mathbf{K}$ whose every cohesive product models $T_{\mathrm{ext}}$.

It follows by the argument in the proof of Theorem~\ref{thm:sufficient-age-realisation} that every cohesive product of $(\mathcal{A}_s)_{s\in\omega}$ is isomorphic to $\mathcal{F}$. Indeed, since each factor is a member of $\mathbf{K}$, the embedding axioms $T_{\mathrm{emb}}$ are satisfied in every factor and thus transfer to any cohesive product. Now Theorem~\ref{thm:hodges-axioms} implies that every cohesive product models $\Th(\mathcal{F})$, and countable categoricity guarantees that every such cohesive product is isomorphic to $\mathcal{F}$, proving the third assertion.
\end{proof}

\subsection{Realising models of pseudofinite theories as cohesive products of uniformly decidable sequences of finite structures}
\label{subsec:pseudofinite}

\begin{definition}
Let $\mathfrak{L}$ be a language, and let $\mathbf{K}$ be an isomorphism-closed class of finite $\mathfrak{L}$-structures. A complete consistent theory $T$ is \emph{$\mathbf{K}$-pseudofinite} if every finite subset of $T$ has a model in $\mathbf{K}$. If $\mathbf{K}$ is the class of all finite $\mathfrak{L}$-structures, we say that $T$ is \emph{pseudofinite}.

An $\mathfrak{L}$-structure $\mathcal{A}$ is said to be $\mathbf{K}$-pseudofinite, or pseudofinite, if its theory possesses the corresponding property.
\end{definition}

It is well established that a structure $\mathcal{A}$ is $\mathbf{K}$-pseudofinite if and only if $\mathcal{A}$ admits a sequence of members of $\mathbf{K}$ at least one of whose nonprincipal ultraproducts is elementarily equivalent to $\mathcal{A}$.

Let $(\mathcal{A}_n)_{n\in\omega}$ be a uniformly decidable sequence of members of $\mathbf{K}$, and let $C$ be cohesive. By the ultrafilter extension theorem, we extend the ultrafilter $\mathcal{U}_C$ consisting of those Boolean combinations $X$ of c.e.\ sets such that $C\subseteq^* X$ to an ultrafilter $\mathcal{U}$ on $\mathcal{P}(\omega)$. As $\mathcal{U}_C$ contains every cofinite set, it follows that every such extension is nonprincipal. For each sentence $\phi$, the set $\{n:\mathcal{A}_n\models\phi\}$ is computable uniformly in $\phi$, and thus belongs to the Boolean algebra generated by the c.e.\ sets. Hence
$$
C\subseteq^*\{n:\mathcal{A}_n\models\phi\}
\quad\Longleftrightarrow\quad
\{n:\mathcal{A}_n\models\phi\}\in\mathcal{U}_C
\quad\Longleftrightarrow\quad
\{n:\mathcal{A}_n\models\phi\}\in\mathcal{U},
$$
and effective transfer and \Los's theorem now yield the elementary equivalence of $\prod_C\mathcal{A}_n$ and the ultraproduct $\prod_{\mathcal{U}}\mathcal{A}_n$, which need not be countable. In particular, the complete theory of every such cohesive product is $\mathbf{K}$-pseudofinite.

The following theorem characterises when a complete consistent theory $T$ admits a uniformly decidable sequence of finite structures chosen from an isomorphism-closed class $\mathbf{K}$ at least one of whose cohesive products models $T$, and when $T$ admits such a sequence whose every cohesive product models $T$.

When assigning an arithmetical complexity to a theory, we identify the theory with its set of sentence codes.

\begin{theorem}
\label{thm:relative-pseudofinite}
Let $\mathfrak{L}$ be finite, let $\mathbf{K}$ be an isomorphism-closed class of finite $\mathfrak{L}$-structures, and let $T$ be a complete consistent $\mathfrak{L}$-theory.

\begin{enumerate}
\item The following conditions are equivalent.

\begin{enumerate}
\item There is a uniformly decidable sequence of members of $\mathbf{K}$ at least one of whose cohesive products is a model of $T$.

\item There is a uniformly decidable sequence of members of $\mathbf{K}$ whose cohesive product over some cohesive set co-c.e.\ relative to $T$ is a model of $T$.

\item There is a uniformly decidable sequence of members of $\mathbf{K}$ such that every finite subset of $T$ is satisfied by some member of this sequence.
\end{enumerate}

\item The following conditions are equivalent.

\begin{enumerate}
\item There is a uniformly decidable sequence of members of $\mathbf{K}$ whose every cohesive product is a model of $T$.

\item There is a uniformly decidable sequence of members of $\mathbf{K}$ whose cohesive product over every co-c.e.\ cohesive set is a model of $T$.

\item The theory $T$ is $\Delta_2$, and there is a uniformly decidable sequence of members of $\mathbf{K}$ such that every finite subset of $T$ is satisfied by some member of this sequence.
\end{enumerate}
\end{enumerate}
\end{theorem}

\begin{proof}
We begin by establishing the first assertion. The second condition immediately implies the first.

Now suppose that $(\mathcal{A}_n)_{n\in\omega}$ is a uniformly decidable sequence of members of $\mathbf{K}$ whose cohesive product $\prod_C\mathcal{A}_n$ over some cohesive set $C$ models $T$. Let $\Gamma\subseteq T$ be finite. Then $\prod_C\mathcal{A}_n\models\Gamma$, and effective transfer yields $C\subseteq^*\{n:\mathcal{A}_n\models\Gamma\}$. As $C$ is infinite, it follows that there is some factor $\mathcal{A}_n\in\mathbf{K}$ such that $\mathcal{A}_n\models\Gamma$. Hence every finite subset of $T$ is satisfied by some member of $(\mathcal{A}_n)_{n\in\omega}$, so this sequence witnesses the third condition.

Now suppose that the third condition holds, witnessed by a uniformly decidable sequence $(\mathcal{B}_j)_{j\in\omega}$ of members of $\mathbf{K}$. Enumerate each candidate infinitely often, and denote the resulting sequence by $(\mathcal{A}_n)_{n\in\omega}$. Fix a bijective effective coding $\ulcorner\cdot\urcorner$ of all $\mathfrak{L}$-sentences. For each $k$, consider the true signed initial fragment
$$
\Gamma_k=\{\chi:\ulcorner\chi\urcorner<k\ \&\ \chi\in T\}\cup\{\neg\chi:\ulcorner\chi\urcorner<k\ \&\ \chi\notin T\}.
$$
Completeness yields $\Gamma_k\subseteq T$. By hypothesis, $\Gamma_k$ is satisfied by some $\mathcal{B}_j$, so infinitely many members of $(\mathcal{A}_n)_{n\in\omega}$ model $\Gamma_k$. Set $n_0=0$, and for each $k>0$, let $n_k$ be the least $n>n_{k-1}$ such that $\mathcal{A}_n\models\Gamma_k$. Since $\Gamma_0$ is empty, this defines a strictly increasing sequence such that, for every $k$ and every sentence $\chi$ with $\ulcorner\chi\urcorner<k$, $\mathcal{A}_{n_k}\models\chi$ if and only if $\chi\in T$.

The sequence $(n_k)_{k\in\omega}$ is computable relative to $T$, so $X=\{n_k:k\in\omega\}$ is an infinite set computable in $T$. Relativising Theorem~\ref{thm:coce-cohesive} and Remark~\ref{rem:carrier-cohesive} yields $C\subseteq X$ which is co-c.e.\ relative to $T$ and cohesive for the sets c.e.\ relative to $T$. In particular, $C$ is cohesive in the ordinary sense. Every sentence of $T$ holds at almost every index in $X$, and thus almost everywhere on $C$, so it follows by effective transfer that $\prod_C\mathcal{A}_n\models T$. This completes the proof of the first equivalence.

We now turn to the second assertion. That the first condition implies the second is immediate.

Now suppose that the second condition holds, witnessed by a uniformly decidable sequence $(\mathcal{A}_n)_{n\in\omega}$ of members of $\mathbf{K}$. We show that the truth values of sentences in the factors yield a computable approximation of $T$. For every sentence $\phi$, the set $\{n:\mathcal{A}_n\models\phi\}$ is computable uniformly in $\phi$. We claim that this set is cofinite whenever $\phi\in T$. Suppose otherwise. Then the set $\{n:\mathcal{A}_n\models\neg\phi\}$ is a computable infinite set, and Remark~\ref{rem:carrier-cohesive} provides a co-c.e.\ cohesive set $C\subseteq\{n:\mathcal{A}_n\models\neg\phi\}$. By effective transfer, $\prod_C\mathcal{A}_n\models\neg\phi$, contrary to the hypothesis that every cohesive product over a co-c.e.\ cohesive set models $T$. If $\phi\notin T$, then completeness guarantees $\neg\phi\in T$. Applying the same argument to $\neg\phi$ demonstrates that $\phi$ holds in only finitely many factors. Hence, for every sentence $\phi$, $\mathcal{A}_n\models\phi$ for all sufficiently large $n$ if and only if $\phi\in T$.

Identifying $T$ with its set of sentence codes, define $f:\omega^2\to\{0,1\}$ by
$$
f(\ulcorner\chi\urcorner,n)=
\begin{cases}
1&\text{if }\mathcal{A}_n\models\chi,\\
0&\text{if }\mathcal{A}_n\models\neg\chi.
\end{cases}
$$
The function $f$ is total computable, and it follows by the preceding argument that $\lim_{n\to\infty}f(\ulcorner\chi\urcorner,n)$ is $1$ or $0$ according to whether $\chi\in T$ or $\neg\chi\in T$ for every sentence $\chi$. Thus $T$ is $\Delta_2$. Moreover, fixing any co-c.e.\ cohesive set, the resulting cohesive product models $T$, and the first equivalence implies that there is a uniformly decidable sequence of members of $\mathbf{K}$ such that every finite subset of $T$ is satisfied by some member of this sequence.

Now suppose that $T$ is $\Delta_2$, and let $(\mathcal{B}_j)_{j\in\omega}$ be a uniformly decidable sequence of members of $\mathbf{K}$ such that every finite subset of $T$ is satisfied by some $\mathcal{B}_j$. Choose a total computable function $f:\omega^2\to\{0,1\}$ such that $\lim_{s\to\infty}f(\ulcorner\chi\urcorner,s)$ is $1$ or $0$ according to whether $\chi\in T$ or $\neg\chi\in T$ for every sentence $\chi$. We use this approximation to select finite structures in $\mathbf{K}$ whose theories converge to $T$.

As the present approximations $f(\ulcorner\chi\urcorner,s)$ are not necessarily consistent at stage $s$, a search for a model of these approximations among the $\mathcal{B}_j$ is not guaranteed to halt. We thus instead consider finitely many candidates and effectively choose a candidate that models the longest initial segment of the present approximations admitting a model among the considered candidates. Precisely, for $j\leq s$, let $\ell(j,s)$ be the greatest $k\leq s$ such that, for every sentence $\chi$ with $\ulcorner\chi\urcorner<k$, $\mathcal{B}_j\models\chi$ if and only if $f(\ulcorner\chi\urcorner,s)=1$.

Now let $j_s$ be the least $j\leq s$ for which $\ell(j,s)$ is maximum, and set $\mathcal{A}_s=\mathcal{B}_{j_s}$. As the candidates $\mathcal{B}_0,\mathcal{B}_1,\mathcal{B}_2,\ldots$ are uniformly decidable and are members of $\mathbf{K}$, and our selection procedure is computable, it follows that $(\mathcal{A}_s)_{s\in\omega}$ is a uniformly decidable sequence of members of $\mathbf{K}$.

We verify that the theories converge to $T$. Fix $k$, and consider the true signed initial fragment
$$
\Gamma_k=\{\chi:\ulcorner\chi\urcorner<k\ \&\ \chi\in T\}\cup\{\neg\chi:\ulcorner\chi\urcorner<k\ \&\ \chi\notin T\}.
$$
Completeness again yields $\Gamma_k\subseteq T$, and by the choice of the witnessing sequence, some candidate $\mathcal{B}_j$ satisfies $\Gamma_k$. Choose $s_0\geq\max\{j,k\}$ such that $f(\ulcorner\chi\urcorner,s)$ is $1$ or $0$ according to whether $\chi\in T$ or $\neg\chi\in T$ for every sentence $\chi$ with $\ulcorner\chi\urcorner<k$ and every $s\geq s_0$. At each such stage, $\mathcal{B}_j$ is among the candidates considered and has agreement length at least $k$. Hence the selected candidate $\mathcal{A}_s$ also agrees with the first $k$ approximations. Thus, for every sentence $\chi$ with $\ulcorner\chi\urcorner<k$ and every $s\geq s_0$, $\mathcal{A}_s\models\chi$ if and only if $\chi\in T$. It follows that every sentence of $T$ holds in $\mathcal{A}_s$ for all sufficiently large $s$. Now let $C$ be any cohesive set. As every sentence of $T$ holds in $\mathcal{A}_s$ for all sufficiently large $s$, and in particular for all sufficiently large $s\in C$, it follows by effective transfer that $\prod_C\mathcal{A}_s\models T$, as desired.
\end{proof}

\begin{remark}
\label{rem:relative-pseudofinite}
If $\mathbf{K}$ is computably representable, then Proposition~\ref{prop:representation-equivalence} yields a uniformly decidable sequence of structures representing all its isomorphism types, and it follows that the condition in Theorem~\ref{thm:relative-pseudofinite} that $T$ admits a uniformly decidable sequence of members of $\mathbf{K}$ such that every finite subset of $T$ is satisfied by some member of this sequence is equivalent to the $\mathbf{K}$-pseudofiniteness of $T$.
\end{remark}

\begin{corollary}
\label{cor:pseudofinite-realisation}
Let $\mathfrak{L}$ be finite, and let $T$ be a complete consistent $\mathfrak{L}$-theory.

\begin{enumerate}
\item The following conditions are equivalent.

\begin{enumerate}
\item There is a uniformly decidable sequence of finite $\mathfrak{L}$-structures at least one of whose cohesive products is a model of $T$.

\item There is a uniformly decidable sequence of finite $\mathfrak{L}$-structures whose cohesive product over some cohesive set co-c.e.\ relative to $T$ is a model of $T$.

\item The theory $T$ is pseudofinite.
\end{enumerate}

\item The following conditions are equivalent.

\begin{enumerate}
\item There is a uniformly decidable sequence of finite $\mathfrak{L}$-structures whose every cohesive product is a model of $T$.

\item There is a uniformly decidable sequence of finite $\mathfrak{L}$-structures whose cohesive product over every co-c.e.\ cohesive set is a model of $T$.

\item The theory $T$ is pseudofinite and $\Delta_2$.
\end{enumerate}
\end{enumerate}
\end{corollary}

\begin{proof}
As the class of all finite $\mathfrak{L}$-structures clearly admits a uniformly decidable sequence of representatives, Remark~\ref{rem:relative-pseudofinite} implies that for the class $\mathbf{K}$ of all finite structures, the condition that there is a uniformly decidable sequence of members of $\mathbf{K}$ such that every finite subset of $T$ is satisfied by some member of this sequence is equivalent to the pseudofiniteness of $T$. Both equivalences now follow from Theorem~\ref{thm:relative-pseudofinite}.
\end{proof}

Hence, by Corollary~\ref{cor:pseudofinite-realisation}, among complete consistent theories in a finite language, pseudofiniteness alone characterises those theories which admit a cohesive product of a uniformly decidable sequence of finite structures as a model, whereas those theories admitting such a sequence whose every cohesive product is a model are precisely those which are pseudofinite and $\Delta_2$.

Since every cohesive product is at most countable, any cohesive product modelling the theory of a countably categorical structure is isomorphic to that structure. Theorem~\ref{thm:relative-pseudofinite} and Corollary~\ref{cor:pseudofinite-realisation} hence yield criteria for the realisation of countably categorical structures as cohesive products. We now consider such realisations as cohesive products with arbitrary finite factors as well as those whose factors are members of the age of the realised structure, relating this distinction to the finite model property and the finite submodel property.

Let $\mathfrak{L}$ be finite, and let $\mathcal{A}$ be a countably categorical $\mathfrak{L}$-structure. We say that $\mathcal{A}$ has the \emph{finite model property} if every finite subset of $\Th(\mathcal{A})$ has a finite model, and the \emph{finite submodel property} if every finite subset of $\Th(\mathcal{A})$ is satisfied by a finite substructure of $\mathcal{A}$. As $\mathcal{A}$ is countably categorical, it follows from the Ryll-Nardzewski theorem that $\mathcal{A}$ is locally finite; see~\cite[Corollary~7.3.2]{hodges93}. Hence the finite model property and the finite submodel property are respectively equivalent to the pseudofiniteness and the $\Age(\mathcal{A})$-pseudofiniteness of $\Th(\mathcal{A})$.

While it is clear that the finite submodel property implies the finite model property, Macpherson~\cite[Question~3.2.2]{macpherson11} asks whether the converse holds.

By Corollary~\ref{cor:pseudofinite-realisation}, the finite model property is equivalent to the existence of a uniformly decidable sequence of finite $\mathfrak{L}$-structures with a cohesive product isomorphic to $\mathcal{A}$, while Theorem~\ref{thm:relative-pseudofinite} establishes that there exists a uniformly decidable sequence of members of the age of $\mathcal{A}$ witnessing that $\mathcal{A}$ has the finite submodel property if and only if $\mathcal{A}$ arises as a cohesive product of a uniformly decidable sequence of members of its age. This motivates the following effective analogue of Macpherson's question.

\begin{question}
\label{quest:effective-macpherson}
Does there exist a countably categorical structure $\mathcal{A}$ in a finite language $\mathfrak{L}$ which arises as a cohesive product of a uniformly decidable sequence of finite structures but cannot be realised as any cohesive product of any uniformly decidable sequence of members of its age?
\end{question}

If additionally $\Th(\mathcal{A})$ is $\Delta_2$, then by Theorem~\ref{thm:relative-pseudofinite} and Corollary~\ref{cor:pseudofinite-realisation}, one may equivalently require, in either case, an appropriate sequence whose every cohesive product is isomorphic to $\mathcal{A}$.

Equivalently, Question~\ref{quest:effective-macpherson} asks whether there exists a countably categorical structure $\mathcal{A}$ in a finite language such that $\mathcal{A}$ has the finite model property but there is no uniformly decidable sequence of members of $\Age(\mathcal{A})$ such that every finite subset of $\Th(\mathcal{A})$ is satisfied by some member of this sequence.

\begin{remark}
\label{rem:finite-age-description}
A sufficient condition for the finite model property to imply the finite submodel property is the existence of a finite set $T_{\Age(\mathcal{A})}\subseteq\Th(\mathcal{A})$ defining the age among finite structures. More precisely, suppose that, for every finite $\mathfrak{L}$-structure $\mathcal{B}$, $\mathcal{B}\models T_{\Age(\mathcal{A})}$ if and only if $\mathcal{B}\in\Age(\mathcal{A})$. If $\mathcal{A}$ has the finite model property and $\Gamma\subseteq\Th(\mathcal{A})$ is finite, it follows that $\Gamma\cup T_{\Age(\mathcal{A})}\subseteq\Th(\mathcal{A})$ is finite and thus has a finite model $\mathcal{E}$. Then $\mathcal{E}\models T_{\Age(\mathcal{A})}$, so $\mathcal{E}$ is a member of the age of $\mathcal{A}$, thus establishing the finite submodel property.
\end{remark}

Theorem~\ref{thm:arbitrary-age-separation} establishes the separation in Question~\ref{quest:effective-macpherson} when uniform decidability is weakened to uniform computability.

\subsection{Realising Fra\"iss\'e limits as cohesive products of uniformly decidable sequences of finite structures}
\label{subsec:decidable-fraisse-arbitrary}

We now consider the realisation of countably infinite Fra\"iss\'e limits in finite languages as cohesive products of uniformly decidable sequences of arbitrary finite structures, without requiring that these structures are members of the age of the realised Fra\"iss\'e limit. It follows from Corollary~\ref{cor:pseudofinite-realisation} that if the Fra\"iss\'e limit $\mathcal{F}$ of a Fra\"iss\'e class $\mathbf{K}$ arises as every cohesive product of some uniformly decidable sequence of finite structures, then $\Th(\mathcal{F})$ is pseudofinite and $\Delta_2$. We now show that the latter necessary condition is satisfied whenever $\mathbf{K}$ is computably representable and uniformly locally finite.

\begin{proposition}
\label{prop:limit-theory-delta2}
Let $\mathfrak{L}$ be finite, and let $\mathbf{K}$ be a computably representable uniformly locally finite Fra\"iss\'e class of $\mathfrak{L}$-structures with countably infinite Fra\"iss\'e limit $\mathcal{F}$. Then $\Th(\mathcal{F})\leq_T\emptyset^\prime$. In particular, $\Th(\mathcal{F})$ is $\Delta_2$.
\end{proposition}

\begin{proof}
By Proposition~\ref{prop:representation-equivalence}, fix a uniformly decidable sequence $(\mathcal{A}_j)_{j\in\omega}$ covering all isomorphism types in $\mathbf{K}$. For each $n\geq 1$, we effectively enumerate in stages all pairs of the form $(\langle\vec{a}\rangle_{\mathcal{A}_j},\vec{a})$ by varying $j\in\omega$ and $\vec{a}\in A_j^n$. At each stage, the finite closure is computed by Lemma~\ref{lem:finite-closure}, and we determine whether the generated substructure together with its generating tuple is isomorphic to any pair previously enumerated.

We record isomorphism types as they appear in this enumeration, and whenever a new isomorphism type appears at some stage, we query $\emptyset^\prime$ to determine the satisfaction of the $\Sigma_1$ condition that there exists a later stage at which a further new isomorphism type of an $n$-generated pair appears. If the oracle answers in the affirmative, we continue the enumeration until the next new type appears. Otherwise, we halt and output the finite collection of isomorphism types of $n$-generated pairs recorded up to the present stage. Since $\mathbf{K}$ is uniformly locally finite, there are only finitely many isomorphism types of $n$-generated pairs, so this procedure halts.

Applying Lemma~\ref{lem:finite-diagrams} to the resulting finite collection of isomorphism types computes the embedding axiom for $n$ in $T_{\mathrm{emb}}$, so this procedure yields an enumeration of $T_{\mathrm{emb}}$ that is computable relative to $\emptyset^\prime$. Since $T_{\mathrm{ext}}$ is c.e.\ by Proposition~\ref{prop:effective-extension-axioms}, the full axiomatisation $T_{\mathrm{ext}}\cup T_{\mathrm{emb}}$ is c.e.\ relative to $\emptyset^\prime$. As $T_{\mathrm{ext}}\cup T_{\mathrm{emb}}$ axiomatises the complete theory $\Th(\mathcal{F})$ by Theorem~\ref{thm:hodges-axioms}, and any complete theory with an axiomatisation that is c.e.\ relative to an oracle is computable relative to that oracle, it follows that $\Th(\mathcal{F})\leq_T\emptyset^\prime$, as required.
\end{proof}

Corollary~\ref{cor:pseudofinite-realisation} together with Proposition~\ref{prop:limit-theory-delta2} yields the characterisation of Fra\"iss\'e limits realisable as cohesive products of uniformly decidable sequences of arbitrary finite structures.

\begin{corollary}
\label{cor:decidable-fraisse-arbitrary}
Let $\mathfrak{L}$ be finite, let $\mathbf{K}$ be a computably representable Fra\"iss\'e class of finite $\mathfrak{L}$-structures, and let $\mathcal{F}$ be its countably infinite Fra\"iss\'e limit. The following are equivalent.

\begin{enumerate}
\item There is a uniformly decidable sequence of finite $\mathfrak{L}$-structures at least one of whose cohesive products is isomorphic to $\mathcal{F}$.

\item $\mathbf{K}$ is uniformly locally finite, and $\Th(\mathcal{F})$ is pseudofinite.

\item There is a uniformly decidable sequence of finite $\mathfrak{L}$-structures whose every cohesive product is isomorphic to $\mathcal{F}$.
\end{enumerate}
\end{corollary}

\begin{proof}
The third assertion immediately implies the first.

To see that the first assertion implies the second, suppose that the first assertion holds. By Theorem~\ref{thm:effective-saturation}, the cohesive product is recursively saturated, so Proposition~\ref{prop:saturation-ulf} implies that $\mathbf{K}$ is uniformly locally finite, while Corollary~\ref{cor:pseudofinite-realisation} implies that $\Th(\mathcal{F})$ is pseudofinite, establishing the second assertion.

It remains to demonstrate that the second assertion implies the third. Suppose that the second assertion holds. Then Proposition~\ref{prop:limit-theory-delta2} implies that $\Th(\mathcal{F})$ is $\Delta_2$, and as $\Th(\mathcal{F})$ is pseudofinite and $\Delta_2$, Corollary~\ref{cor:pseudofinite-realisation} supplies a uniformly decidable sequence of finite $\mathfrak{L}$-structures whose every cohesive product models $\Th(\mathcal{F})$. Countable categoricity then ensures that every such cohesive product is isomorphic to $\mathcal{F}$, proving the third assertion.
\end{proof}

\begin{remark}
Let $\mathbf{K}$ be a computably representable uniformly locally finite Fra\"iss\'e class in a finite language, with countably infinite Fra\"iss\'e limit $\mathcal{F}$. It follows from Corollary~\ref{cor:decidable-fraisse-arbitrary} and Theorem~\ref{thm:decidable-fraisse-age} that the finite submodel property for $\mathcal{F}$ characterises the realisability of $\mathcal{F}$ as a cohesive product of a uniformly decidable sequence of members of its age, whereas the finite model property for $\mathcal{F}$ characterises the realisability of $\mathcal{F}$ as a cohesive product of a uniformly decidable sequence of arbitrary finite structures. In either case, this realisability is equivalent to the existence of such a sequence whose every cohesive product is isomorphic to $\mathcal{F}$. Further, if additionally $T_{\mathrm{emb}}$ is equivalent to a finite set of sentences, then it follows from Remark~\ref{rem:finite-age-description} that the finite model and finite submodel properties are equivalent for $\mathcal{F}$.
\end{remark}

\section{Examples and non-examples}
\label{sec:examples}

We established in Theorem~\ref{thm:age-realisation-criterion} that a countably infinite locally finite Fra\"iss\'e limit $\mathcal{F}$ in a finite language can be realised as every cohesive product of some uniformly computable sequence of members of its age if and only if its age is computably representable and uniformly locally finite. Allowing arbitrary finite factors, Theorem~\ref{thm:universal-sequence} realises every countably infinite uniformly locally finite Fra\"iss\'e limit in a fixed finite language among the cohesive products of a single uniformly computable sequence. For uniformly decidable factors from the age, Theorem~\ref{thm:decidable-fraisse-age} additionally requires that every finite subset of $\Th(\mathcal{F})$ has a model in the age. In this section, we consider some particular Fra\"iss\'e limits that illustrate where this additional finite satisfiability condition is satisfied, and that test the sharpness of the hypotheses governing these realisations.

Generic relational structures in finite languages and the countable random graph provide instances where this finite satisfiability condition holds, admitting realisations as cohesive products of uniformly decidable, and hence uniformly computable, sequences of members of their ages over every cohesive set, as established in Proposition~\ref{prop:generic-realisations}. However, Propositions~\ref{prop:rational-order} and~\ref{prop:atomless-boolean} establish that the rational linear order and the countable atomless Boolean algebra each admit a uniformly computable sequence of members of its age whose every cohesive product is isomorphic to it, whereas the failure of pseudofiniteness excludes any realisation of either structure by a uniformly decidable sequence of finite structures, not necessarily drawn from its age. Further, the countable atomless Boolean algebra provides an example in a language containing function symbols.

Finally, we consider the sharpness of our hypotheses. By Proposition~\ref{prop:permutation-class} and Theorem~\ref{thm:permutation-obstruction}, the class of finite permutation structures yields a locally finite Fra\"iss\'e limit that fails to be uniformly locally finite, while by Example~\ref{ex:infinite-relational-language}, the class of finite colourings yields a uniformly locally finite Fra\"iss\'e limit in an infinite language of unary relation symbols.

In each case, by Propositions~\ref{prop:permutation-class} and~\ref{prop:saturation-ulf} in the former and Example~\ref{ex:infinite-relational-language} in the latter, the Fra\"iss\'e limit omits a computable quantifier-free type, so effective saturation, by Theorem~\ref{thm:effective-saturation}, precludes its realisation as a cohesive product of uniformly computable structures over any $\Delta_2$ cohesive set, demonstrating that neither uniform local finiteness nor finiteness of the language can be omitted from Theorem~\ref{thm:age-realisation-criterion}.

\subsection{Generic relational structures and the random graph}
\label{subsec:generic-examples}

By Corollary~\ref{cor:relational-age}, every computably representable Fra\"iss\'e class $\mathbf{K}$ in a finite relational language with countably infinite Fra\"iss\'e limit $\mathcal{F}$ admits a uniformly computable sequence of members of $\mathbf{K}$ whose every cohesive product is isomorphic to $\mathcal{F}$. To obtain a uniformly decidable sequence of members of $\mathbf{K}$ whose cohesive products are isomorphic to $\mathcal{F}$, Theorem~\ref{thm:decidable-fraisse-age} requires that every finite subset of $\Th(\mathcal{F})$ has a model in $\mathbf{K}$. For both the generic relational structures and the countable random graph, this condition is satisfied, and Lemma~\ref{lem:finite-axiom-search} thus supplies a uniformly decidable sequence of members of their respective ages whose every cohesive product is isomorphic to the corresponding Fra\"iss\'e limit, as established in Proposition~\ref{prop:generic-realisations}.

Let $\mathfrak{L}$ be a finite nonempty relational language, and let $\mathbf{K}$ be the class of all finite $\mathfrak{L}$-structures with Fra\"iss\'e limit $\mathcal{F}_{\mathfrak{L}}$. Since every finite $\mathfrak{L}$-structure belongs to $\mathbf{K}$, the embedding axioms $T_{\mathrm{emb}}$ hold in every $\mathfrak{L}$-structure, so Theorem~\ref{thm:hodges-axioms} implies that the extension axioms $T_{\mathrm{ext}}$ alone axiomatise $\Th(\mathcal{F}_{\mathfrak{L}})$. By Proposition~\ref{prop:effective-extension-axioms}, $T_{\mathrm{ext}}$ is c.e., and Hodges~\cite[Theorem~7.4.1]{hodges93} establishes that $\mathcal{F}_{\mathfrak{L}}$ is its unique countably infinite model up to isomorphism.

The countable random graph $\mathcal{R}$ is the Fra\"iss\'e limit of the class of all finite graphs. Its complete theory is axiomatised by the graph axioms together with the extension axioms
$$
\forall\vec{x}\,\Bigl(\bigwedge_{i<j<k}x_i\neq x_j\longrightarrow\exists z\,\bigl(\bigwedge_{i<k}z\neq x_i\land\bigwedge_{i\in S}E(z,x_i)\land\bigwedge_{i<k\ \&\ i\notin S}\neg E(z,x_i)\bigr)\Bigr),
$$
where $\vec{x}=(x_0,\ldots,x_{k-1})$, $k\geq 1$, and $S\subseteq\{0,\ldots,k-1\}$. These extension axioms together with the graph axioms form a c.e.\ set of sentences whose unique countably infinite model up to isomorphism is $\mathcal{R}$.

It is established by Fagin~\cite{fagin76} that every finite subset of $\Th(\mathcal{F}_{\mathfrak{L}})$ and of $\Th(\mathcal{R})$ is satisfied by a member of the age of $\mathcal{F}_{\mathfrak{L}}$ and of $\mathcal{R}$, respectively.

\begin{proposition}
\label{prop:generic-realisations}
For each of the following structures, there exists a uniformly decidable sequence of members of its age whose every cohesive product is isomorphic to that structure.

\begin{enumerate}
\item The Fra\"iss\'e limit $\mathcal{F}_{\mathfrak{L}}$ of all finite structures in any fixed finite nonempty relational language $\mathfrak{L}$.

\item The countable random graph $\mathcal{R}$.
\end{enumerate}
\end{proposition}

\begin{proof}
Suppose first that $\mathfrak{L}$ is a finite nonempty relational language, and let $\mathbf{K}$ be the class of all finite $\mathfrak{L}$-structures. The extension axioms $T_{\mathrm{ext}}$ form a c.e.\ set of sentences axiomatising $\Th(\mathcal{F}_{\mathfrak{L}})$. By Fagin~\cite{fagin76}, every finite subset of $T_{\mathrm{ext}}$ has a finite model in $\mathbf{K}$. Since $\mathfrak{L}$ is finite, a uniformly decidable sequence covering all isomorphism types of $\mathbf{K}$ is obtained by effectively enumerating all structures on finite nonempty initial segments of $\omega$. Applying Lemma~\ref{lem:finite-axiom-search} to this sequence yields a uniformly decidable sequence of members of $\mathbf{K}$ whose every cohesive product models $T_{\mathrm{ext}}$, and as $T_{\mathrm{ext}}$ has only infinite models and a unique countably infinite model up to isomorphism, every such cohesive product is isomorphic to $\mathcal{F}_{\mathfrak{L}}$.

Similarly, the members of the age of $\mathcal{R}$ are precisely the finite models of the graph axioms, so Corollary~\ref{cor:finite-model-representation} supplies a uniformly decidable sequence covering all of their isomorphism types. As every finite subset of $\Th(\mathcal{R})$ has a model in this age, Lemma~\ref{lem:finite-axiom-search} yields a uniformly decidable sequence of finite graphs whose every cohesive product models $\Th(\mathcal{R})$. Since $\Th(\mathcal{R})$ is countably categorical, every such cohesive product is isomorphic to $\mathcal{R}$, as desired.
\end{proof}

\begin{remark}
\label{rem:generic-theories}
In both cases, the axiomatisation determines a complete theory, and as the axiomatisation is c.e., the complete theory is decidable. Further, since every finite subset of the axioms has a model in the age, it follows that both complete theories are pseudofinite. Hence the hypotheses of Corollary~\ref{cor:pseudofinite-realisation} are satisfied with decidability in place of the $\Delta_2$ hypothesis.
\end{remark}

\subsection{Finite linear orders and the rational order}
\label{subsec:orders}

\begin{proposition}
\label{prop:rational-order}
There is a uniformly computable sequence $(\mathcal{L}_n)_{n\in\omega}$ of finite linear orders whose every cohesive product is isomorphic to $(\mathbb{Q};<)$. However, no uniformly decidable sequence of finite structures in the language of linear orders has a cohesive product isomorphic to $(\mathbb{Q};<)$.
\end{proposition}

\begin{proof}
Since the usual linear-order axioms form a finite set of sentences, Corollary~\ref{cor:finite-model-representation} establishes that the class of finite linear orders is computably representable. The class clearly satisfies the hereditary and joint embedding properties, while amalgamation is obtained by identifying the common substructure and interleaving the remaining elements within each interval. The Fra\"iss\'e limit of this class is $(\mathbb{Q};<)$. Since the language of linear orders is finite and relational, Corollary~\ref{cor:relational-age} supplies a uniformly computable sequence $(\mathcal{L}_n)_{n\in\omega}$ of finite linear orders whose every cohesive product is isomorphic to $(\mathbb{Q};<)$.

For the negative assertion, observe that every finite linear order satisfies the sentence
$$
\phi\equiv\exists u\,\forall x\,(u<x\lor u=x),
$$
whereas $(\mathbb{Q};<)$ satisfies $\neg\phi$. Thus the finite set consisting of the linear-order axioms together with $\neg\phi$ is a finite subset of $\Th(\mathbb{Q};<)$ with no finite model, so $\Th(\mathbb{Q};<)$ is not pseudofinite. By Corollary~\ref{cor:pseudofinite-realisation}, it follows that no uniformly decidable sequence of finite structures in the language of linear orders has a cohesive product isomorphic to $(\mathbb{Q};<)$, completing the proof.
\end{proof}

Thus Proposition~\ref{prop:rational-order} yields a cohesive product of uniformly computable finite structures whose complete theory is not pseudofinite.

\begin{remark}
By Proposition~\ref{prop:finite-uniform-decidability}, it follows that for any sequence $(\mathcal{L}_n)_{n\in\omega}$ witnessing Proposition~\ref{prop:rational-order}, no computable function can return the canonical finite-set indices for the domains $L_n$ uniformly in $n$. Indeed, while uniform decidability necessarily yields such a computable function, and thereby provides the uniform computability of the endpoints and adjacent pairs of $\mathcal{L}_n$, uniform computability does not necessitate such effectiveness. To see this, fix a cohesive set $C$ and observe that if a partial computable function $\Phi$ selects the order-least element of $\mathcal{L}_n$ for almost all $n\in C$, then by Remark~\ref{rem:representative-restriction} we may identify $\Phi$ with a representative of an element $[\Phi]\in\prod_C\mathcal{L}_n$, and $C\subseteq^*\{n:\mathcal{L}_n\models\forall x\,(\Phi(n)<x\lor\Phi(n)=x)\}$. As the formula $\forall x\,(y<x\lor y=x)$ is $\Pi_1$, effective transfer implies that $[\Phi]$ is a least element in $\prod_C\mathcal{L}_n$, contrary to the fact that $\prod_C\mathcal{L}_n\cong(\mathbb{Q};<)$, with a symmetric contradiction arising for order-greatest elements from the formula $\forall x\,(x<y\lor x=y)$. Similarly, if for some element $[\Phi]\in\prod_C\mathcal{L}_n$ a partial computable function $\Psi$ selects the immediate successor of $\Phi(n)$ in $\mathcal{L}_n$ for almost all $n\in C$, then by Remark~\ref{rem:representative-restriction} we may identify $\Psi$ with a representative of an element $[\Psi]\in\prod_C\mathcal{L}_n$, and
$$
C\subseteq^*\{n:\mathcal{L}_n\models\Phi(n)<\Psi(n)\land\forall z\,\neg(\Phi(n)<z\land z<\Psi(n))\}.
$$
As the formula $x<y\land\forall z\,\neg(x<z\land z<y)$ defining adjacency is equivalent to a $\Pi_1$ formula, effective transfer implies that $[\Psi]$ is an immediate successor of $[\Phi]$ in the product, contradicting the density of $(\mathbb{Q};<)$, and an identical argument applies to immediate predecessors.
\end{remark}

\subsection{Finite Boolean algebras and the countable atomless Boolean algebra}
\label{subsec:boolean-algebras}

We next consider an example in a language with function symbols. Let $\mathfrak{L}=\{\wedge,\vee,\neg,0,1\}$ be the language of Boolean algebras, and let $\mathbf{BA}$ be the class of nontrivial finite Boolean algebras. The class $\mathbf{BA}$ is a Fra\"iss\'e class whose Fra\"iss\'e limit is the countable atomless Boolean algebra.

\begin{proposition}
\label{prop:atomless-boolean}
There is a uniformly computable sequence $(\mathcal{B}_n)_{n\in\omega}$ of nontrivial finite Boolean algebras whose every cohesive product is isomorphic to the countable atomless Boolean algebra. However, no uniformly decidable sequence of finite structures in the language of Boolean algebras has any cohesive product isomorphic to the countable atomless Boolean algebra.
\end{proposition}

\begin{proof}
Since a finite axiomatisation of Boolean algebras together with $0\neq 1$ defines $\mathbf{BA}$ among finite $\mathfrak{L}$-structures, Corollary~\ref{cor:finite-model-representation} establishes that $\mathbf{BA}$ is computably representable. As a Boolean algebra generated by $n$ elements has at most $2^{2^n}$ elements, $\mathbf{BA}$ is uniformly locally finite. Theorem~\ref{thm:age-realisation-criterion} thus yields a uniformly computable sequence $(\mathcal{B}_n)_{n\in\omega}$ of members of $\mathbf{BA}$ whose every cohesive product is isomorphic to the countable atomless Boolean algebra, as desired.

For the negative assertion, let
$$
\phi\equiv\exists a\,\bigl(a\neq 0\land\forall b\,(b\wedge a=b\longrightarrow(b=0\lor b=a))\bigr)
$$
be the sentence asserting the existence of an atom. Every member of $\mathbf{BA}$ satisfies $\phi$, whereas the countable atomless Boolean algebra satisfies $\neg\phi$. The finite set consisting of the axioms of Boolean algebras together with $0\neq 1$ and $\neg\phi$ is therefore a finite subset of the complete theory of the Fra\"iss\'e limit with no finite model, so the complete theory of the Fra\"iss\'e limit is not pseudofinite. By Corollary~\ref{cor:decidable-fraisse-arbitrary}, no uniformly decidable sequence of finite $\mathfrak{L}$-structures has any cohesive product isomorphic to the countable atomless Boolean algebra.
\end{proof}

\subsection{Finite permutations and their Fra\"iss\'e limit}
\label{subsec:permutations}

We now consider a locally finite Fra\"iss\'e limit that fails to be uniformly locally finite. Let $\mathfrak{L}=\{\sigma\}$ be the finite language consisting of a unary function symbol $\sigma$. A \emph{permutation structure} is an $\mathfrak{L}$-structure in which $\sigma$ is interpreted as a bijection. In particular, every finite permutation structure is a disjoint union of finite cycles.

For $k\geq 1$, let $\mathcal{C}_k$ denote the directed $k$-cycle, with $\sigma$ acting as the successor permutation on the cycle, and define $\mathcal{P}=\bigsqcup_{k\geq 1}\aleph_0\mathcal{C}_k$ as the permutation structure consisting of countably infinitely many disjoint copies of $\mathcal{C}_k$ for every $k\geq 1$.

\begin{proposition}
\label{prop:permutation-class}
The class $\mathbf{P}$ of finite permutation structures is a computably representable Fra\"iss\'e class with Fra\"iss\'e limit $\mathcal{P}$. The Fra\"iss\'e limit is locally finite but not uniformly locally finite.
\end{proposition}

\begin{proof}
We first establish that $\mathbf{P}$ is a Fra\"iss\'e class. Indeed, any substructure of a finite permutation structure is closed under $\sigma$, and is therefore a union of cycles, which establishes the hereditary property. The joint embedding property is witnessed by disjoint union. Finally, to verify the amalgamation property, let $f_i:\mathcal{A}\hookrightarrow\mathcal{B}_i$ for $i<2$ be embeddings of finite permutation structures, and note that each embedding maps a cycle onto a cycle of the same length. From the disjoint union $\mathcal{B}_0\sqcup\mathcal{B}_1$, we construct an amalgam by identifying $f_0(a)$ with $f_1(a)$ for each $a\in A$ while preserving the disjointness of all remaining cycles. The induced action of $\sigma$ on the identified cycles, combined with the original actions on the disjoint remainder, yields the desired finite permutation amalgam.

As a function on a finite domain is bijective if and only if it is injective, $\mathbf{P}$ is precisely the class of finite models of the sentence $\forall x\,\forall y\,\bigl(\sigma(x)=\sigma(y)\longrightarrow x=y\bigr)$, and it follows from Corollary~\ref{cor:finite-model-representation} that $\mathbf{P}$ is computably representable.

Now every finitely generated substructure of $\mathcal{P}$ is a finite union of cycles, so $\Age(\mathcal{P})\subseteq\mathbf{P}$. Conversely, every finite permutation structure embeds into $\mathcal{P}$, as $\mathcal{P}$ contains infinitely many cycles of each positive length, so $\Age(\mathcal{P})=\mathbf{P}$. To verify the extension property, let $\mathcal{A}\subseteq\mathcal{B}$ be finite permutation structures, and let $e:\mathcal{A}\hookrightarrow\mathcal{P}$ be an embedding. Every cycle of $\mathcal{B}$ that intersects $A$ is contained entirely in $A$. We may therefore extend $e$ to an embedding of $\mathcal{B}$ into $\mathcal{P}$ by mapping each cycle in $B\setminus A$ to a distinct cycle of the same length in $\mathcal{P}$ that is disjoint from the image of $e$. By Lemma~\ref{lem:fraisse-extension}, it follows that $\mathcal{P}$ is the Fra\"iss\'e limit of $\mathbf{P}$.

Finally, since any element of a $k$-cycle generates the entire cycle, the cardinalities of singly generated substructures in $\mathbf{P}$ and $\mathcal{P}$ are unbounded, establishing the failure of uniform local finiteness.
\end{proof}

\begin{theorem}
\label{thm:permutation-obstruction}
The structure $\mathcal{P}$ is not isomorphic to a cohesive product of any uniformly computable sequence of structures over any $\Delta_2$ cohesive set.

Further, $\mathcal{P}$ is not isomorphic to a cohesive product of any uniformly $1$-decidable sequence of structures over any cohesive set.

The factors in either assertion need not be finite or permutation structures.
\end{theorem}

\begin{proof}
Both assertions follow at once from Corollary~\ref{cor:product-ulf}.
\end{proof}

\subsection{Relational Fra\"iss\'e limits in infinite languages}
\label{subsec:infinite-languages}

We next demonstrate that finiteness of the language cannot be omitted. In particular, we consider the uniformly locally finite computably representable Fra\"iss\'e class $\mathbf{K}$ of all finite colourings, and demonstrate that its Fra\"iss\'e limit $\mathcal{F}$ omits a computable quantifier-free type. As any cohesive product over a $\Delta_2$ cohesive set is $\Sigma_1$-recursively saturated by Theorem~\ref{thm:effective-saturation}, it follows that $\mathcal{F}$ cannot be written as any such cohesive product.

\begin{example}
\label{ex:infinite-relational-language}
Let $\mathfrak{L}=\{P_i:i\in\omega\}$ be an infinite computable language of unary relation symbols, and let $\mathbf{K}$ consist of the finite structures in which every element satisfies exactly one $P_i$.

This class is computably representable. Indeed, any structure on $\{0,\ldots,n-1\}$ with $n\geq 1$ in $\mathbf{K}$ is determined by a colouring $(c_0,\ldots,c_{n-1})\in\omega^n$ assigning colour $c_j$ to element $j$, with $P_i(j)$ satisfied if and only if $c_j=i$. An effective listing of all such finite tuples yields a uniformly computable sequence of finite structures covering all isomorphism types in $\mathbf{K}$, and since each domain is a known finite initial segment of $\omega$, the sequence is uniformly decidable, and the full domain list yields a generating tuple for each structure.

The hereditary property is immediate, disjoint unions provide joint embeddings, and amalgamations are obtained by identifying the common substructure and preserving the colours of all remaining elements. Thus $\mathbf{K}$ is a Fra\"iss\'e class. Its Fra\"iss\'e limit $\mathcal{F}$ has infinitely many elements of each colour, and every element has exactly one colour. The extension property is thus verified by choosing new elements of the required colours.

Every $n$-tuple of elements of $\mathcal{F}$ generates at most $n$ elements, so $\mathbf{K}$ is uniformly locally finite. However, consider the computable quantifier-free type $p(x)=\{\neg P_i(x):i\in\omega\}$. Each finite subset of $p(x)$ is satisfied in $\mathcal{F}$ by an element whose colour is not mentioned, but no element realises the whole type. If $\mathcal{F}$ is isomorphic to a cohesive product either of a uniformly computable sequence of structures over a $\Delta_2$ cohesive set or of a uniformly $1$-decidable sequence of structures over any cohesive set, then Theorem~\ref{thm:effective-saturation} implies that $\mathcal{F}$ is $\Sigma_1$-recursively saturated, contrary to the omitted type; in neither case need the factors be finite or belong to $\mathbf{K}$. Thus no uniformly computable sequence of structures, and in particular none consisting of members of $\mathbf{K}$, can realise $\mathcal{F}$ over a $\Delta_2$ cohesive set, or hence over every cohesive set, and no uniformly $1$-decidable sequence can realise $\mathcal{F}$ over any cohesive set, so uniform local finiteness does not suffice in an infinite relational language.
\end{example}

\section*{Acknowledgements}

The author is grateful to Paul Shafer for many discussions and for reviewing earlier drafts of this article, and to Dugald Macpherson and Vincenzo Mantova for further helpful discussions.

\bibliographystyle{amsalpha}
\bibliography{references}

\end{document}